\documentclass[hidelinks,onefignum,onetabnum]{siamart220329}
\usepackage{subcaption}
\usepackage{hyperref}
\usepackage{cleveref}
\makeatletter
\@namedef{ver@subfigure.sty}{9999/12/31}
\makeatother

\usepackage{lipsum}
\usepackage{amsfonts}
\usepackage{graphicx}
\usepackage{epstopdf}
\usepackage{algorithmic}
\usepackage{makecell}
\usepackage{epsfig}
\usepackage{color}
\usepackage{amssymb}
\usepackage{amsmath}
\usepackage{subfigure} 
\usepackage{amsmath}
\usepackage{multirow}
\usepackage{graphicx}
\usepackage{float}
\usepackage{tabularx} 
\usepackage{subcaption}
\allowdisplaybreaks

\ifpdf
  \DeclareGraphicsExtensions{.eps,.pdf,.png,.jpg}
\else
  \DeclareGraphicsExtensions{.eps}
\fi

\newsiamremark{rmk}{Remark}
\newsiamremark{hypothesis}{Hypothesis}
\newsiamthm{claim}{Claim}
\newsiamthm{lem}{Lemma}

\headers{Second-Order Splitting Method for Stokes-Parabolic Problem}{J. Zhao, Q. Zhang and S. Sun}

\title{Novel Second-Order Predictor-Corrector Splitting Methods Based on a Penalty Method for Biot Consolidation Model
\thanks{Submitted to the editors.
}}

\author{
Jijing Zhao\thanks{Key Laboratory of Intelligent Computing and Application (Tongji University), Ministry of Education, and Department of Mathematics, Tongji University, Shanghai, 200092, P. R. China
  (\email{jijingzhao@tongji.edu.cn}, \email{2511914@tongji.edu.cn}, \email{qingcheng@tongji.edu.cn}, \email{suns@tongji.edu.cn}).}
\and Qi Zhang  \footnotemark[2] 
\and Qing Cheng \footnotemark[2] 
\thanks{Corresponding authors.} 
  \and  Shuyu Sun\footnotemark[2] \footnotemark[3]
}

\usepackage{amsopn}

\usepackage{bm}

\headers{{Penalty-Based Predictor--Corrector Splitting for Biot's Model}}{{J. Zhao, Q. Zhang, Q. Cheng, and S. Sun}}

\title{{Penalty-Based Second-Order Predictor--Corrector Splitting Methods for Biot's Consolidation Model}%
\thanks{Submitted to the editors.}}

\ifpdf
\hypersetup{
  pdftitle={Penalty-Based Second-Order Predictor-Corrector Splitting Methods for Biot's Consolidation Model},
  pdfauthor={J. Zhao, Q. Zhang, Q. Cheng, and S. Sun}
}
\fi

\begin{document}
\small
\maketitle

\begin{abstract}
We propose and analyze two non-iterative, second-order predictor--corrector splitting methods for the Stokes--parabolic system arising from the three-field formulation of Biot's consolidation model. The construction embeds a penalty correction directly into the discrete recurrence: the flow and mechanics subproblems are advanced sequentially in either order, and a final correction compensates for the preceding splitting error. Both orderings are shown to be algebraically equivalent to Crank--Nicolson discretizations augmented by consistent third-difference Schur-complement stabilizations. For the flow-first method, we prove second-order temporal convergence under compatible startup, inf-sup, material-parameter, and mild time-step assumptions. For the mechanics-first method, elimination of the corrected mechanics variables identifies a normalized correction operator $\rho_h$; a positive-real $G$-stability argument then yields second-order convergence for arbitrary time steps when $\rho_h<4/13$. The mesh-independent condition $\lambda>9\mu/(2\widetilde{\beta}^2)$ is sufficient for this bound. Thus, neither analysis requires the classical weak-coupling condition imposed on semi-explicit schemes, although both retain stated material/infsup assumptions. Numerical experiments confirm the optimal rates in strongly coupled regimes and illustrate the methods on three-dimensional brain and footing poroelasticity problems.
\end{abstract}



\section{Introduction}
	\label{intro}
We consider the quasi-static Biot poroelasticity model \cite{BM55, BM72}, which describes the interaction between the deformation of a porous elastic medium and the flow of fluid through its pore space. Such models arise in a variety of applications, including geomechanics, subsurface flow, reservoir engineering, soil consolidation, and biomechanics. Let $\Omega\subset\mathbb{R}^d$, $d=2,3$, be a bounded polygonal (or polyhedral) domain with boundary $\partial\Omega$, and set $\Omega_T=\Omega\times(0,T]$.
In its classical two-field formulation, the primary unknowns are the displacement $\boldsymbol{u}$ of the porous skeleton and the pore pressure $p$. The governing equations form an elliptic–parabolic coupled system:
\begin{equation}\label{govern1}
\begin{aligned}
-\nabla\cdot\boldsymbol{\sigma}(\boldsymbol{u})
+\alpha\nabla p
&=\boldsymbol{f}
&&\text{in }\Omega_T,\\
\partial_t\bigl(c_0p+\alpha\nabla\cdot\boldsymbol{u}\bigr)
-\nabla\cdot(\kappa\nabla p)
&=q
&&\text{in }\Omega_T.
\end{aligned}
\end{equation}
For a homogeneous isotropic elastic medium, the Cauchy stress tensor is given by
\begin{equation*}
\boldsymbol{\sigma}(\boldsymbol{u})=
2\mu\boldsymbol{\varepsilon}(\boldsymbol{u})
+\lambda(\nabla\cdot\boldsymbol{u})\boldsymbol{I},
\qquad
\boldsymbol{\varepsilon}(\boldsymbol{u})=
\frac{1}{2}
\left(
\nabla\boldsymbol{u}+(\nabla\boldsymbol{u})^T
\right),
\end{equation*}
where $\lambda$ and $\mu$ are the Lamé parameters and $\boldsymbol{I}$ denotes the identity tensor. The remaining material parameters are the specific storage coefficient $c_0>0$, the Biot–Willis coefficient $\alpha\in(0,1]$, and the isotropic hydraulic conductivity $\kappa$. {Here, $\boldsymbol{f}$ and $q$ denote the body force and the fluid source or sink, respectively.}

For the coupled elliptic–parabolic systems arising from the Biot model, fully coupled methods preserve the intrinsic coupling structure and generally provide robust numerical approximations. However, the simultaneous solution of the coupled variables may lead to substantial computational costs, especially for large-scale three-dimensional problems or high-order spatial discretizations. This has motivated the development of decoupling strategies that treat the
flow and mechanics subproblems separately, thereby allowing existing solvers
and preconditioning techniques to be applied to the individual subproblems.
A widely studied class consists of iterative splitting methods, which are typically formulated as fixed-point iterations with suitable stabilization to ensure convergence. Representative examples include fixed-stress and undrained split schemes \cite{kim1,kim2,MW2013,gu23}, both of which admit natural physical interpretations. Their convergence has been established at both the continuous and fully discrete levels using fixed-point arguments. Higher-order iterative schemes based on the fixed-stress splitting have been investigated in \cite{altmann2024higher}, where appropriate stabilization is incorporated to retain higher-order temporal accuracy. The performance of these iterative methods can be further improved through the choice of an optimal stabilization parameter \cite{Storvik2019}.
Non-iterative splitting methods provide an alternative by advancing the coupled system through a single sequence of subproblem solves at each time step. For elliptic--parabolic systems, a first-order sequential scheme was proposed and analyzed in \cite{semi-explicit_2021,altnonlinear} under a weak-coupling condition, with optimal error estimates obtained through an associated delay-system formulation. This approach was subsequently extended to a second-order scheme in \cite{semi-explicit_2023}. {For isotropic poroelasticity, the latter condition is quantified by $\omega:=\alpha^2M_B/(\mu+\lambda)\leq 1/5$; it limits the physical coupling strength through the Biot modulus $M_B$.} Stabilization-based variants were developed in \cite{CMAse,jscse}, for which unconditional energy stability can be established for the first-order scheme. Related stabilization techniques have also been incorporated into parallel splitting schemes \cite{zhaojcp,zhaojsc}.

An alternative representation of the Biot system is obtained by adopting
the total-pressure formulation
\cite{siam2016,lee_mixed_2019}. The total pressure is defined by
$
\xi=\alpha p-\lambda\nabla\cdot\boldsymbol{u},
$
and is treated as an independent unknown. This reformulation leads to a
three-field description in terms of $(\boldsymbol{u},\xi,p)$ and is known
to provide a suitable framework for avoiding the volumetric locking that
can occur in discretizations of the conventional displacement--pressure
formulation \cite{yi_study_2017,siam2016}. In terms of these three variables,
the elliptic-parabolic system \eqref{govern1} takes the following
Stokes-parabolic form:
\begin{subequations}\label{3f}
\begin{align}
-\nabla\cdot
\left(2\mu\varepsilon(\boldsymbol{u})-\xi\boldsymbol{I}\right)
&=\boldsymbol{f},\\
\nabla\cdot\boldsymbol{u}
+\frac{1}{\lambda}\xi
-\frac{\alpha}{\lambda}p
&=0,\label{3fb}\\
\left(c_0+\frac{\alpha^2}{\lambda}\right)\partial_t p
-\frac{\alpha}{\lambda}\partial_t\xi
+\nabla\cdot\left(-\kappa\nabla p\right)
&=q.\label{3fc}
\end{align}
\end{subequations}
Various decoupling strategies have been developed for the resulting
Stokes--parabolic coupled system. In \cite{cai23jsc}, two first-order
decoupled schemes were proposed and analyzed, with optimal convergence rates
established. Subsequently, a fully coupled scheme based on a second-order
time discretization was studied in \cite{gu2024a}. In \cite{lee2019},
a decoupled method combining a first-order explicit treatment with the
Crank--Nicolson discretization was proposed for the {Stokes--parabolic}
coupled problem.

{Another approach to decoupling is based on a penalty perturbation of the
coupled system. In our previous work \cite{Zhaoima}, this idea was developed
at the continuous level by introducing a perturbed Stokes--parabolic problem,
for which an $\mathcal{O}(\delta)$ perturbation estimate was established. Here the perturbation is embedded in a discrete predictor--corrector recurrence, which introduces a multistep third difference and requires control of the startup and accumulated splitting errors. More precisely, in \cite{Zhaoima} a time-derivative penalty term associated with either the displacement or pressure is introduced into one subproblem. The magnitude of this perturbation is controlled by a small parameter $\delta$. Let $(\boldsymbol{u}^{\delta},p^{\delta})$ denote the solution of the continuously perturbed problem. For $t\in(0,T]$, that analysis gives}
\begin{equation}
\| \varepsilon( \boldsymbol{u}(t)-\boldsymbol{u}^{\delta}(t))\|_{L^2(\Omega)} + \|p(t)-p^{\delta}(t)\|_{L^2(\Omega)} \leq C \delta,
\end{equation}
{where $C$ is constant independent of $\delta$. This estimate shows that the penalty perturbation introduces an error of order $\mathcal{O}(\delta)$. Hence, to retain the desired temporal order, the penalty error should be commensurate with the time-discretization error. Setting $\delta=\Delta t^2$ and applying operator splitting decomposes the perturbed system into a sequence of independent subproblems. The perturbation therefore acts as a correction for the splitting error. This observation motivates the present predictor--corrector framework, in which an additional correction step compensates for the error generated during prediction.}

{In this work, we propose two predictor--corrector splitting methods for the Stokes--parabolic system. The framework permits the flow and elasticity subproblems to be solved sequentially in either order. Each scheme first predicts an intermediate variable, then solves the decoupled subproblems in sequence, and finally applies a correction. The approach accommodates a broad class of spatial discretizations, provided that the finite element pair used for the Stokes subproblem satisfies the inf-sup condition.}

{For the flow-first method, we prove second-order convergence in time. The estimate does not require the weak-coupling bound, but assumes $\lambda\geq20\mu/\widetilde{\beta}^2$, where $\widetilde{\beta}$ is the inf-sup constant measured with the $H^1$ norm. For the mechanics-first method, we identify the normalized Schur-complement correction $\rho_h$ and prove second-order temporal convergence whenever $\rho_h<4/13$. The inf-sup estimate shows that $\lambda>9\mu/(2\widetilde{\beta}^2)$ is sufficient, and the resulting estimate has no time-step restriction. Numerical experiments with large coupling parameters, a three-dimensional footing benchmark, and a three-dimensional brain poroelasticity model examine the accuracy of both schemes.}
    
{The remainder of the paper is organized as follows. Section~\ref{equation} states the initial and boundary conditions and derives the weak formulation of the Stokes--parabolic problem. Section~\ref{sch} presents both decoupled schemes, proves temporal error estimates for both orderings, and interprets both matrix algorithms as stabilized formulations. Section~\ref{experience} reports numerical experiments, and Section~\ref{con} concludes the paper.}

	\section{Initial–boundary conditions and weak formulation}\label{equation}
	{To close the system \eqref{govern1}, we prescribe the following boundary conditions:}
	\begin{equation}
		\begin{aligned} \notag
			\hat{\boldsymbol{\sigma}}(\boldsymbol{u}, p) \boldsymbol{n}  &= \boldsymbol{f}_1 \quad \text{on } \Gamma_t := \partial\Omega_{t} \times (0, T),\\
			\boldsymbol{u}&= 0 \quad \text{on } \Gamma_u := \partial\Omega_{u} \times (0, T),\\
			{\kappa} \nabla p \cdot \boldsymbol{n}  &= g  \quad \text{on } \Gamma_N := \partial\Omega_{N} \times (0, T),\\
			p &= 0  \quad \text{on } \Gamma_D := \partial\Omega_{D} \times (0, T).
		\end{aligned}
	\end{equation} 
	{Here, $\boldsymbol{n}$ is the outward unit normal and $\hat{\boldsymbol{\sigma}}(\boldsymbol{u},p)=\boldsymbol{\sigma}(\boldsymbol{u})-\alpha p\boldsymbol{I}$ is the total stress. We assume $\partial\Omega_t\cup\partial\Omega_u=\partial\Omega$ and $\partial\Omega_N\cup\partial\Omega_D=\partial\Omega$, with $|\Gamma_u|>0$ and $|\Gamma_D|>0$.}
   {The initial conditions are}
	\begin{equation}\label{ini}
		\boldsymbol{u}(x,0) = \boldsymbol{u}_0(x), \quad p(x,0) = p_{0}(x) \quad \text{in } \Omega .
	\end{equation}	
	{The reformulated system \eqref{3f} is supplemented by the same boundary and initial conditions. The initial triple must satisfy the algebraic compatibility condition}
	\begin{equation}\label{initial-compatibility}
{\mathcal{D}(\boldsymbol{u}_0,\phi)+\mathcal{S}(\xi_0,\phi)=\mathcal{C}(p_0,\phi)\qquad\forall\phi\in W.}
	\end{equation}
	{Equivalently $\xi_0=\alpha p_0-\lambda\nabla\cdot\boldsymbol{u}_0$ in $L^2(\Omega)$, and the definitions of the operators and function spaces are given below. This compatibility is required when the algebraic constraint is differentiated below.}

In the literature \cite{kim1,kim2,coussy1995mechanics}, the storage
coefficient $c_0$ is also commonly expressed in terms of the Biot modulus
$M_B$ as
\[
c_0=\frac{1}{M_B}
=\frac{\alpha-\phi}{K_s}+\frac{\phi}{K_f},
\]
where $\phi$ is the porosity, and $K_s$ and $K_f$ denote the bulk moduli
of the solid matrix and pore fluid, respectively.
{The Lam\'e parameters $\lambda$ and $\mu$ are related to Young's modulus $E$ and Poisson's ratio $\nu$ by}
\begin{equation*}
    \lambda = \frac{E\nu}{(1+\nu)(1-2\nu)},
    \qquad
    \mu = \frac{E}{2(1+\nu)}.
\end{equation*}

{We use the standard Sobolev spaces $W^{m,s}(\Omega)$ and write $H^m(\Omega)=W^{m,2}(\Omega)$, with norm $\|\cdot\|_m$, for $m=0,1,2,\ldots$. The space $H^m_{0,\Gamma}(\Omega)$ consists of functions in $H^m(\Omega)$ whose trace vanishes on $\Gamma\subset\partial\Omega$.}
{For a domain $D$, the $L^2(D)$ inner product is $(v,w)_D=\int_D vw\,dx$; the subscript is omitted when $D=\Omega$. For vector-valued functions, $(\boldsymbol{v},\boldsymbol{w})=\int_\Omega\sum_{i=1}^d v_iw_i\,dx$ and $\|\boldsymbol{v}\|_0=(\int_\Omega\sum_{i=1}^d v_i^2\,dx)^{1/2}$. The notation $\langle\cdot,\cdot\rangle_\Gamma$ denotes the corresponding boundary duality pairing (or $L^2$ inner product when both arguments are square-integrable).}

{We introduce the spaces}
    $$ {\boldsymbol{V} =  H^1_{0,\Gamma_u}(\Omega)^d, \quad W = L^2(\Omega), \quad  M =  H^1_{0,\Gamma_D}(\Omega).}$$
	Assuming \( \left|\Gamma_u \right| > 0 \), Korn's inequality holds in \( \boldsymbol{V} \). Specifically, there exists a constant \( C_k = C_k(\Omega, \Gamma_u) > 0 \) such that
	\begin{equation}\label{corn}
		\|\boldsymbol{u}\|_{1} \leq C_k \|\varepsilon(\boldsymbol{u})\|_{0}, \quad \forall \, \boldsymbol{u} \in \boldsymbol{V}.
	\end{equation}
{For the analysis below we additionally assume that the traction part has positive measure and that $\operatorname{div}\boldsymbol{V}=L^2(\Omega)$. Equivalently, there exists $\widetilde{\beta}=\widetilde{\beta}(\Omega,\Gamma_u)>0$ such that}
	\begin{equation}
	    	\sup_{\boldsymbol{u} \in \boldsymbol{V}} \frac{(\operatorname{div} \boldsymbol{u}, q)}{\|\boldsymbol{u}\|_{1}} \geq {\widetilde{\beta}} \|q\|_{0}, \quad \forall \, q \in L^2(\Omega).\label{infsup-c}
	\end{equation}
{If $\Gamma_u=\partial\Omega$, the divergence has zero mean and \eqref{infsup-c} is valid only for $q\in L^2_0(\Omega)$. That case requires separating the mean of the total pressure and is not covered by the full-$L^2$ inf-sup argument used in Section~\ref{sch}.}
	{For later use, we define the bilinear forms}
    	$$
	\begin{aligned}
		& \mathcal{A} \left( \boldsymbol{u}, \boldsymbol{v} \right) =2 \mu \int_{\Omega} \varepsilon(\boldsymbol{u}): \varepsilon(\boldsymbol{v}), \quad   \mathcal{D} \left( \boldsymbol{u}, \phi \right) =\int_{\Omega}  (\nabla \cdot \boldsymbol{u})\phi, \quad  \mathcal{B} \left( p, \psi \right) =\int_{\Omega} \kappa  \nabla p \cdot \nabla \psi ,\\
	&	 \mathcal{S} \left( \xi, \phi \right) =\frac{1}{\lambda} \int_{\Omega} \xi \phi, \quad    \mathcal{Q} \left(  p, \psi \right) =(c_0+\frac{\alpha^2}{\lambda}) \int_{\Omega} p \psi , \quad  \mathcal{C}  \left( p, \phi \right)
= \int_{\Omega} \frac{\alpha}{\lambda} p \phi  .
	\end{aligned}
	$$
   {The variational formulation of the Stokes--parabolic problem \eqref{3f} is therefore: find $\boldsymbol{u}\in C^1([0,T];\boldsymbol{V})$, $\xi\in C^1([0,T];W)$, and $p\in C^1([0,T];M)$ such that}
	\begin{subequations}\label{weakforu-diff}
    \begin{align}
		 \mathcal{A} \left( \boldsymbol{u}, \boldsymbol{v} \right)- {\mathcal{D} \left( \boldsymbol{v},\xi \right)} &= (\boldsymbol{f}, \boldsymbol{v})+ \langle \boldsymbol{f}_1,\boldsymbol{v} \rangle_{\Gamma_t}  ,& \forall \boldsymbol{v} \in \boldsymbol{V},\label{weakforu1}\\
		\mathcal{D} \left(  \boldsymbol{u}, \phi \right) + \mathcal{S} ( \xi, \phi)  &= \mathcal{C} \left( {p}, \phi \right), & \forall \phi \in W,\label{weakforu2}\\
		\mathcal{Q} \left(  \partial_t p, \psi \right) - \mathcal{C} \left(   \partial_t \xi ,\psi \right)  + \mathcal{B} (  p,  \psi) &= (q, \psi)+\langle  g,\psi\rangle_{\Gamma_N},& \forall \psi \in M.\label{weakforu3}
	\end{align}
    \end{subequations}
  
{Following \cite{cai23jsc,lee2019}, differentiating the second equation with respect to time gives}
\begin{align}\notag
     \left( \nabla \cdot \partial_t \boldsymbol{u}, \phi \right) +\left(  \frac{1}{\lambda} \partial_t \xi, \phi \right)  &=\left(\frac{\alpha}{\lambda} \partial_t{p}, \phi \right).
\end{align}
This differentiated constraint is equivalent to the original algebraic constraint only when \eqref{initial-compatibility} holds. 
{We therefore consider the equivalent formulation}
	\begin{subequations}\label{weakforu}
    \begin{align}
			 \mathcal{A} \left( \boldsymbol{u}, \boldsymbol{v} \right)- \mathcal{D} \left(\boldsymbol{v},\xi\right) &= (\boldsymbol{f}, \boldsymbol{v}) + \langle \boldsymbol{f}_1,\boldsymbol{v} \rangle_{\Gamma_t}, \quad {\forall\boldsymbol{v}\in\boldsymbol{V}},\label{weak1}\\
			\mathcal{D} \left( \partial_t \boldsymbol{u}, \phi \right) + \mathcal{S} (\partial_t  \xi, \phi)  &= \mathcal{C} \left(\partial_t  {p}, \phi \right), \quad {\forall\phi\in W},\label{weak2}\\
			\mathcal{Q} \left(  \partial_t p, \psi \right) - \mathcal{C} \left(   \partial_t \xi ,\psi \right)  + \mathcal{B} (  p,  \psi) &= (q, \psi)+\langle  g,\psi\rangle_{\Gamma_N}, \quad {\forall\psi\in M}. \label{weak3}
	\end{align}
    \end{subequations}
{The system \eqref{weak1}--\eqref{weak3} strongly couples the displacement $\boldsymbol{u}$, total pressure $\xi$, and fluid pressure $p$. A monolithic method solves all three fields simultaneously at every time step. We consider operator-splitting methods that separate the mechanics and flow subproblems; whether this separation reduces total computational cost depends on the linear solvers and matrix reuse and is not asserted by the present analysis.}

{We use the following operator-induced norms:}
\begin{align*}
&\|\boldsymbol{u}\|_{\mathcal{A}}^2 
:=  \mathcal{A} \left( \boldsymbol{u}, \boldsymbol{u} \right), \quad   \|p\|_{\mathcal{B}}^2
:=  \mathcal{B} \left( p, p \right)
, \quad \|p\|_{\mathcal{Q}}^2
:=  \mathcal{Q} \left( p, p \right)
, \\
& \|\xi\|_{\mathcal{S}}^2
:=  \mathcal{S} \left( \xi, \xi \right)
, \quad 
 \|\phi \|_{\mathcal{C}}^2 :=  \mathcal{C} \left( \phi,\phi \right) .
\end{align*}
	{We also define the norm associated with the constant coefficient $c_0$ by}
$
\|\phi\|_{c_0}^2 := (c_0 \phi, \phi).
$

 {By \eqref{infsup-c} and $\|\boldsymbol{v}\|_{\mathcal{A}}\leq\sqrt{2\mu}\|\boldsymbol{v}\|_1$, the divergence operator satisfies}
\begin{equation}
\inf_{q \in W} \sup_{\boldsymbol{v} \in \boldsymbol{V}}
\frac{\mathcal{D}( \boldsymbol{v}, q)}
{\|\boldsymbol{v}\|_{\mathcal{A}} \, \|q\|_{L^2}}
\ge {\beta:=\frac{\widetilde{\beta}}{\sqrt{2\mu}}} > 0.
\end{equation}

	\section{\texorpdfstring{{Time-Discrete Splitting Schemes, Matrix Formulations, and Temporal Analysis}}{Time-Discrete Splitting Schemes, Matrix Formulations, and Temporal Analysis}}\label{sch}

{Let $\phi^n$ denote an approximation to $\phi(t_n)$ on a uniform temporal grid with step size $\Delta t=t_{n+1}-t_n$. We use the averages}
\[
\phi^{n+\frac12}
:=
\frac{\phi^{n+1}+\phi^n}{2},
\qquad
\widetilde{\phi}^{n+\frac12}
:=
\frac{\widetilde{\phi}^{n+1}+{\phi}^{n}}{2},
\]
{at the intermediate time $t_{n+1/2}$, where $\widetilde{\phi}^{n+1}$ is a predicted value at $t_{n+1}$. For time-dependent data we use endpoint averages, for example $\boldsymbol{f}^{n+1/2}=(\boldsymbol{f}(t_{n+1})+\boldsymbol{f}(t_n))/2$, and analogously for $\boldsymbol{f}_1$, $q$, and $g$. Unless stated otherwise, $C$ denotes a generic positive constant independent of the discretization parameters.}
{For any function $f$, define the difference operators}
\begin{align*}
    &A(f^n) := 2f^n - 3f^{n-1} + f^{n-2},\\
&B(f^{n+1}) := f^{n+1}-3f^n + 3f^{n-1} - f^{n-2}.
\end{align*}
{The quotient $A(f^n)/\Delta t$ is a second-order extrapolation of $\partial_t f$ at $t_{n+1/2}$ based on previous time levels, whereas Taylor expansion gives $B(f^{n+1})=\mathcal{O}((\Delta t)^3)$.}
{Because these formulas use the levels $n-2,n-1,n$, both splitting algorithms start at $n=2$. Given the compatible initial triple at $t_0$, we compute the triples at $t_1$ and $t_2$ by two successive monolithic Crank--Nicolson steps, using the same spatial spaces as the splitting method. This startup is used for both Algorithms~\ref{al1} and \ref{al2}. In the temporal analysis, the starting triples may more generally be any compatible second-order approximations satisfying the startup bounds stated below.}
\subsection{\texorpdfstring{{Flow-First Splitting Scheme}}{Flow-First Splitting Scheme}}
{We first propose a second-order splitting scheme for $t_{n+1}\in(0,T]$, $n=2,\ldots,N$, in which the flow subproblem precedes the elasticity subproblem.}

	{\textbf{Step 1 (pressure prediction).}}
    {Given $(\xi^{n-2},\xi^{n-1},\xi^{n})\in W$ and $p^n\in M$, find $\widetilde{p}^{n+1}\in M$ such that}
	\begin{equation}
		\begin{aligned}\label{s1}
			\mathcal{Q}(\frac{\widetilde{p}^{n+1}-p^n}{\Delta t}, \psi) - \mathcal{C} \left(   \frac{A(\xi^n)}{\Delta t} , \psi \right)&
			+  \mathcal{B}(\widetilde{p}^{n+1/2}, \psi) \\
            =  (q^{n+1/2}, \psi) &+ \langle g^{n+1/2}, \psi \rangle_{\Gamma_N} ,& \forall \psi \in M.
		\end{aligned}
	\end{equation}
    
	{\textbf{Step 2 (Stokes solver).} Given $\widetilde{p}^{n+1},p^n\in M$ and $(\boldsymbol{u}^n,\xi^n)\in\boldsymbol{V}\times W$, find $(\boldsymbol{u}^{n+1} \!\!, \xi^{n+1})\in\boldsymbol{V}\times W$ such that}
	\begin{align}\label{s21}
		\mathcal{A} (\boldsymbol{{u}}^{n+1/2}, \boldsymbol{v})- \mathcal{D} \left(\boldsymbol{v}, {\xi}^{n+1/2} \right) &= (\boldsymbol{f}^{n+1/2}, \boldsymbol{v}) +  \langle \boldsymbol{f}^{n+1/2}_1, \boldsymbol{v} \rangle_{\Gamma_t} ,& \forall \boldsymbol{v} \in \boldsymbol{V},\\
		\mathcal{D} \left(\boldsymbol{{u}}^{n+1}-\boldsymbol{{u}}^{n}, \phi \right) + \mathcal{S} ({\xi}^{n+1}-{\xi}^{n}, \phi) &=  \mathcal{C} \left(  \widetilde{p}^{n+1}-p^n, \phi \right), & \forall \phi \in W.  \label{s22}
	\end{align}

{\textbf{Step 3 (pressure correction).}}
{Given $(\boldsymbol{u}^{n+1},\xi^{n+1})\in\boldsymbol{V}\times W$ and $\widetilde{p}^{n+1}\in M$, find $p^{n+1}\in M$ such that}
	\begin{equation}
		\begin{aligned}\label{s3}
			\mathcal{Q} \left({{p}^{n+1}-\widetilde{p}^{n+1}}, \psi \right) &
			+ \Delta t    \mathcal{B} \left(\frac{{p}^{n+1}-\widetilde{p}^{n+1}}{2}, \psi \right) 
            =  \mathcal{C} \left(  B(\xi^{n+1}) , \psi  \right) ,& \forall \psi \in M.
		\end{aligned}
	\end{equation}

{We next describe the spatial discretization and the resulting fully discrete scheme.}
Let $\mathcal{T}_h$ be a shape-regular partition of $\Omega \subset \mathbb{R}^d$ 
into triangles ($d=2$) or tetrahedra ($d=3$), with $h$ denoting the maximum 
element diameter. For the displacement-total pressure pair $(\boldsymbol{u}, \xi)$, 
we select finite element spaces $\boldsymbol{V}_h \times W_h$ satisfying the 
discrete inf-sup condition: there exists a constant ${\widetilde{\beta}_h} > 0$, 
independent of $h$, such that
\begin{align*}
    \inf_{0 \neq \xi_h \in W_h} \sup_{0 \neq \boldsymbol{v}_h \in \boldsymbol{V}_h}
    \frac{\mathcal{D}(\boldsymbol{v}_h, \xi_h)}
    {\|\boldsymbol{v}_h\|_{1}\|\xi_h\|_{0}}
    \geq {\widetilde{\beta}_h} > 0.
\end{align*}
{We assume $\inf_h\widetilde{\beta}_h\geq\widetilde{\beta}>0$. The corresponding constant for the energy norm is $\beta_h=\widetilde{\beta}_h/\sqrt{2\mu}$, consistent with the continuous scaling above.}
Admissible choices include the Taylor--Hood element and the 
MINI element, among others. The pressure variable $p$ is 
approximated in a separate space $M_h$, which may be chosen as a standard 
continuous Lagrange space of appropriate polynomial degree. The system matrices
$\mathbf{A}_m \in \mathbb{R}^{n_u \times n_u}$, 
$\mathbf{D}_m \in \mathbb{R}^{n_\xi \times n_u}$, 
$\mathbf{B}_m, \mathbf{Q}_m \in \mathbb{R}^{n_p \times n_p}$, 
$\mathbf{S}_m \in \mathbb{R}^{n_\xi \times n_\xi}$, and 
${\mathbf{C}_m \in \mathbb{R}^{n_\xi \times n_p}}$ are the {standard finite element matrices assembled from} the bilinear forms 
$\mathcal{A}$, $\mathcal{D}$, $\mathcal{B}$, $\mathcal{Q}$, $\mathcal{S}$, 
and $\mathcal{C}$, respectively. 

{On these finite element spaces, the monolithic Crank--Nicolson scheme is}
    \begin{equation}
\begin{aligned}\label{coupled1}
\mathbf{A}_{m}\boldsymbol{u}_h^{n+1/2} - {\mathbf{D}}_{m}^T \xi_h^{n+1/2} &= {\mathbf{F}}_m^{n+1/2}, \\
{\mathbf{D}}_m(\boldsymbol{u}_h^{n+1} -\boldsymbol{u}_h^{n})+ {\mathbf{S}}_m(\xi_h^{n+1}-\xi_h^{n})   &= {\mathbf{C}}_m (p_h^{n+1}-p_h^{n}), \\
-{\mathbf{C}}^T_{m}  ( \xi_h^{n+1}-\xi_h^{n}) + {\mathbf{Q}}_m  (p_h^{n+1} -p_h^n )+  \Delta t {\mathbf{B}}_m p_h^{n+1/2} &= \Delta t {\mathbf{G}}_m^{n+1/2}.
\end{aligned}
    \end{equation}
{Here, $\mathbf{F}_m\in\mathbb{R}^{n_u}$ and $\mathbf{G}_m\in\mathbb{R}^{n_p}$ are the assembled load vectors associated with $\boldsymbol{f}$ and $\boldsymbol{f}_1$, and with $q$ and $g$, respectively.}

{The fully discrete counterpart of \eqref{s1}--\eqref{s3} separates each time step into the following three sequential subproblems, as summarized in Algorithm~\ref{al1}.}
\begin{algorithm}
\caption{{Flow-first predictor--corrector splitting scheme at time step $n+1$.} \label{al1}}
{\textbf{Step 1: Predict the pressure.} Given $\xi_h^{n-2}$, $\xi_h^{n-1}$, $\xi_h^{n}$, and $p_h^n$, solve for $\widetilde{p}_h^{n+1}$:}
\begin{equation}\label{fd1}
    \mathbf{Q}_m(\widetilde{p}_h^{n+1} - p_h^{n}) 
    + \Delta t\, \mathbf{B}_m \widetilde{p}_h^{n+1/2} 
    = \mathbf{C}^T_m\bigl(A(\xi_h^{n})\bigr) + \Delta t\, \mathbf{G}_m^{n+1/2}.
\end{equation}

{\textbf{Step 2: Solve the Stokes subproblem.} Given $\widetilde{p}_h^{n+1}$, $p_h^{n}$, $\boldsymbol{u}_h^{n}$, and $\xi_h^{n}$, solve for $(\boldsymbol{u}_h^{n+1},\xi_h^{n+1})$:}
\begin{align}\label{fd21}
    \mathbf{A}_m \boldsymbol{u}_h^{n+1/2} 
    - \mathbf{D}_m^T \xi_h^{n+1/2} 
    &= \mathbf{F}_m^{n+1/2}, \\
    \mathbf{D}_m(\boldsymbol{u}_h^{n+1} - \boldsymbol{u}_h^{n}) 
    + \mathbf{S}_m(\xi_h^{n+1} - \xi_h^{n}) 
    &= \mathbf{C}_m(\widetilde{p}_h^{n+1} - p_h^{n}).\label{fd22}
\end{align}

{\textbf{Step 3: Correct the pressure.} Given $\xi_h^{n+1}$ and $\widetilde{p}_h^{n+1}$, solve for $p_h^{n+1}$:}
\begin{equation}\label{fd3}
    \mathbf{Q}_m(p_h^{n+1} - \widetilde{p}_h^{n+1}) 
    + \frac{\Delta t}{2}\,\mathbf{B}_m(p_h^{n+1} - \widetilde{p}_h^{n+1}) 
    = \mathbf{C}^T_m\bigl(B(\xi_h^{n+1})\bigr).
\end{equation}
\end{algorithm}

{We now compare the predictor--corrector system \eqref{fd1}--\eqref{fd3} with the monolithic Crank--Nicolson scheme \eqref{coupled1}. Adding \eqref{fd1} and \eqref{fd3} and using}
$$ A(\xi_h^n)+B(\xi_h^{n+1})=\xi_h^{n+1}-\xi_h^{n} ,$$
{gives}
	\begin{equation}
		\begin{aligned}\notag
{\mathbf{Q}}_m  ({p}_h^{n+1} -p_h^n )-{\mathbf{C}}^T_{m}  (\xi_h^{n+1}-\xi_h^{n}) +  \Delta t  {\mathbf{B}}_m {p}_h^{n+1/2} &= \Delta t  {\mathbf{G}}_m^{n+1/2}.
		\end{aligned}
	\end{equation}
{Step~2 of Algorithm~\ref{al1} gives}
	\begin{align}\notag
    {\mathbf{A}}_{m}\boldsymbol{u}_h^{n+1/2} - {\mathbf{D}}_{m}^T \xi_h^{n+1/2} &= {\mathbf{F}}_m^{n+1/2}, \end{align}
    and \begin{align*}
&{\mathbf{D}}_m(\boldsymbol{u}_h^{n+1} -\boldsymbol{u}_h^{n})+ {\mathbf{S}}_m(\xi_h^{n+1}-\xi_h^{n})  \\
=& {\mathbf{C}}_m (\tilde{p}_h^{n+1}-p_h^{n}) \\
=& {\mathbf{C}}_m ({p}_h^{n+1}-p_h^{n})+{\mathbf{C}}_m (\widetilde{p}_h^{n+1}-{p}_h^{n+1}) \\
=&  {\mathbf{C}}_m ({p}_h^{n+1}-p_h^{n})- {\mathbf{C}}_m \mathbf{{Q}}_*^{-1} \mathbf{C}_m^T (B(\xi_h^{n+1})), 
	\end{align*}
{where $\mathbf{Q}_*=\mathbf{Q}_m+\dfrac{\Delta t}{2}\mathbf{B}_m$ is symmetric positive definite and the final equality follows from \eqref{fd3}. Consequently, \eqref{fd1}--\eqref{fd3} is equivalent to}
	\begin{equation}
		\begin{aligned}\notag
{\mathbf{Q}}_m  ({p}_h^{n+1} -p_h^n )-{\mathbf{C}}^T_{m}  (\xi_h^{n+1}-\xi_h^{n}) +  \Delta t {\mathbf{B}}_m {p}_h^{n+1/2} &= \Delta t {\mathbf{G}}_m^{n+1/2}.\\
     {\mathbf{A}}_{m}\boldsymbol{u}_h^{n+1/2} - {\mathbf{D}}_{m}^T \xi_h^{n+1/2} &= {\mathbf{F}}_m^{n+1/2}, \\
     {\mathbf{D}}_m(\boldsymbol{u}_h^{n+1} -\boldsymbol{u}_h^{n})+ {\mathbf{S}}_m(\xi_h^{n+1}-\xi_h^{n})   + \underbrace{ {\mathbf{C}}_m \mathbf{{Q}}_*^{-1} \mathbf{C}^T_m (B(\xi_h^{n+1}))}_{\text{ stabilization } \mathcal{O}(\Delta t^3) }
=&  {\mathbf{C}}_m ({p}_h^{n+1}-p_h^{n}). \notag
		\end{aligned}
	\end{equation}
{Because $B(f^{n+1})=f^{n+1}-3f^n+3f^{n-1}-f^{n-2}=\mathcal{O}(\Delta t^3)$ by Taylor expansion, comparison with \eqref{coupled1} identifies $\mathbf{C}_m\mathbf{Q}_*^{-1}\mathbf{C}_m^TB(\xi_h^{n+1})$ as an additional third-order stabilization term. Thus, the proposed perturbation-based splitting method is equivalent to a stabilized formulation.}
\begin{rmk}
{Although Crank--Nicolson approximates the solution at $t_{n+1/2}$, the stabilization term $\mathbf{C}_m\mathbf{Q}_*^{-1}\mathbf{C}_m^TB(\xi_h^{n+1})$ is evaluated at $t_{n+1}$. This feature follows naturally from the splitting procedure: the term originates from the error $p_h^{n+1}-\widetilde{p}_h^{n+1}=\mathcal{O}(\Delta t^3)$ at the new time level. Since $B(\xi_h^{n+1})=\mathcal{O}(\Delta t^3)$, division by $\Delta t$ yields an $\mathcal{O}(\Delta t^2)$ contribution to the local truncation error. The stabilization is therefore consistent with the second-order accuracy of the Crank--Nicolson discretization.}
\end{rmk}
    
    {We next derive optimal error estimates for the semidiscrete scheme.}
	\subsection{\texorpdfstring{{Error Estimates}}{Error Estimates}}
	{Define}
	\begin{equation*}
		\begin{aligned}			&e_{\boldsymbol{u}}^{n+1}=\boldsymbol{u}(t_{n+1})-\boldsymbol{u}^{n+1}, \quad e_\xi^{n+1}=\xi(t_{n+1})-\xi^{n+1}, \quad	e_{p}^{n+1}=p(t_{n+1})-p^{n+1}.
		\end{aligned}
	\end{equation*}
{We also introduce the difference operators}
\begin{equation}
    D\phi^{n+1} =  \phi^{n+1}-\phi^{n}, \quad  D^2 \phi^{n+1}=D\phi^{n+1}-D\phi^{n}. \label{diffoper}
\end{equation}  
{For $j=0,1,2$, let $e_{\boldsymbol{u}}^j$, $e_\xi^j$, and $e_p^j$ denote the startup errors. We use the startup quantities}
\begin{align}\label{startup-quantities}
{\mathcal{E}_{\mathrm{st}}}:={}&{\|e_{\boldsymbol{u}}^2\|_{\mathcal A}^2
+\|\alpha e_p^2-e_\xi^2\|_{\mathcal S}^2+\|e_p^2\|_{c_0}^2
+\Delta t\|e_p^2\|_{\mathcal B}^2,}\notag\\
{\mathcal{S}_{\mathrm{st}}}:={}&{\Delta t\|e_p^2\|_{\mathcal B}^2
+{\left(\|De_\xi^1\|_0^2+\|De_\xi^2\|_0^2\right).}}
\end{align}
{The two Crank--Nicolson startup steps are assumed to satisfy $\mathcal{E}_{\mathrm{st}}\leq C(\Delta t)^4\mathcal R$ and $\mathcal{S}_{\mathrm{st}}\leq C(\Delta t)^5\mathcal R$, where $\mathcal R$ is defined in Theorem~\ref{thm2}. Exact starting values are included as a special case. These assumptions record explicitly the startup terms that enter the multistep estimates.}
{We begin by deriving the error equations used in the proof of the main result.}

{Averaging the continuous equations \eqref{weak1} and \eqref{weak2} at $t_{n+1}$ and $t_n$ gives, respectively,}
    \begin{align}
    &\mathcal{A}\left(\frac{\boldsymbol{u}(t_{n+1})+\boldsymbol{u}(t_n)}{2}, \boldsymbol{v}\right)- \mathcal{D} \left(\boldsymbol{v}, \frac{\xi(t_{n+1})+\xi(t_n)}{2} \right) \label{con2} \\
        &\qquad = (\frac{\boldsymbol{f}(t_{n+1})+\boldsymbol{f}(t_n)}{2}, \boldsymbol{v}) +  \left\langle \frac{\boldsymbol{f}_1(t_{n+1})+\boldsymbol{f}_1(t_{n})}{2}, \boldsymbol{v}\right\rangle_{\Gamma_t} .\notag\\
        &\mathcal{D} \left( \Delta t \frac{\partial_t \boldsymbol{u}(t_{n+1})+\partial_t \boldsymbol{u}(t_{n})}{2}, \phi \right) +\mathcal{S} \left( \Delta t \frac{\partial_t \xi(t_{n+1})+\partial_t \xi(t_n)}{2}, \phi \right) \label{conb} \\
        &\qquad = \mathcal{C} \left( \Delta t \frac{{\partial_t p(t_{n+1})+\partial_t p(t_n)}}{2}, \phi \right).\notag
\end{align}
{Subtracting \eqref{s21} from \eqref{con2} yields}
		\begin{align}\label{s51}
		\mathcal{A} \left(e_{\boldsymbol{{u}}}^{n+1/2}, \boldsymbol{v}\right)- \mathcal{D} \left(\boldsymbol{v}, e_{{\xi}}^{n+1/2} \right) = 0  .
        \end{align}
{Similarly, subtracting \eqref{s22} from \eqref{conb} yields}
        \begin{align} \label{t2need} 
		&\mathcal{D} \left(De_{\boldsymbol{{u}}}^{n+1}  , \phi \right) + \mathcal{S} \left(De_{{\xi}}^{n+1}, \phi \right)  -\mathcal{C} \left(  De_p^{n+1}, \phi \right)\\
=&  -\mathcal{D}  \left(\Delta t \frac{\partial_t \boldsymbol{u}(t_{n+1})+\partial_t \boldsymbol{u}(t_{n})}{2}-(\boldsymbol{u}(t_{n+1})-\boldsymbol{u}(t_{n})) ,\phi  \right) \notag \\
    &  - \mathcal{S}  \left(\Delta t \frac{\partial_t \xi(t_{n+1})+\partial_t \xi(t_{n})}{2}-(\xi(t_{n+1})-\xi(t_{n})) ,\phi  \right)\notag \\
    &+ \mathcal{C}  \left(  \Delta t \frac{\partial_t p(t_{n+1})+\partial_t p(t_{n})}{2}-(p(t_{n+1})-p(t_{n})) ,\phi  \right)\notag \\
    & -\mathcal{C}  \left(  \widetilde{p}^{n+1}-p^{n+1} ,\phi \right)\notag.
\end{align}
{Dividing \eqref{s3} by $\Delta t$ and adding the result to \eqref{s1} gives}
	\begin{equation}
		\begin{aligned}\label{t1}
			\mathcal{Q} (\frac{{p}^{n+1}-p^n}{\Delta t}, \psi) - \mathcal{C} \left(   \frac{ \xi^{n+1}-\xi^n}{\Delta t} , \psi \right)&
			+  \mathcal{B} ({p}^{n+1/2}, \psi) \\
            =  (q^{n+1/2}, \psi) &+ \langle g^{n+1/2}, \psi \rangle_{\Gamma_N}.
		\end{aligned}
	\end{equation}
{{Averaging the continuous pressure equation \eqref{weak3} gives}
    \begin{align}\label{errorn1}
      &  \mathcal{Q} \! \left( \frac{ \partial_t p(t_{n+1})+\partial_t p(t_{n})}{2}, \psi \! \right) - \mathcal{C} \! \left(  \frac{\partial_t \xi(t_{n+1})+\partial_t \xi(t_{n})}{2} ,\psi  \!\right)  + \mathcal{B} \! \left(  \frac{p(t_{n+1})+p(t_{n})}{2},  \psi \! \right) \\&= \frac{1}{2}\left(q(t_{n+1})+q(t_{n}), \psi \right)+ \frac{1}{2} \left\langle  g(t_{n+1})+g(t_{n}),\psi \right\rangle_{\Gamma_N}.\notag
    \end{align}}
     {Subtracting \eqref{t1} from \eqref{errorn1} yields}
		\begin{align}\label{et1}
			&\mathcal{Q} \left(\frac{e_{p}^{n+1}-e_p^n}{\Delta t}, \psi \right) -\mathcal{C} \left(  \frac{ e_\xi^{n+1}-e_\xi^n}{\Delta t} , \psi \right)
			+  \mathcal{B} (e_{p}^{n+1/2}, \psi) \\
            =&-\mathcal{Q} \left( \frac{ \partial_t p(t_{n+1})+\partial_t p(t_{n})}{2}-\frac{p(t_{n+1})-p(t_{n})}{\Delta t},\psi \right)\notag \\
            &+  \mathcal{C} \left(   \frac{\partial_t \xi(t_{n+1})+\partial_t \xi(t_{n})}{2}-\frac{\xi(t_{n+1})-\xi(t_{n})}{\Delta t} ,\psi \right).\notag
\end{align}
{The monolithic startup and each subsequent mechanics solve preserve the nodal momentum equation. Hence, using \eqref{s51} and induction from the compatible value at $t_2$, we obtain, for every $n\geq2$,}
		\begin{align}\label{s61}
		\mathcal{A} \left(e_{\boldsymbol{{u}}}^{n+1}, \boldsymbol{v}\right)- \mathcal{D} \left(\boldsymbol{v}, e_{{\xi}}^{n+1} \right) = 0  .
        \end{align}
{Equations \eqref{t2need}, \eqref{et1}, and \eqref{s61} constitute the error equations used in the subsequent analysis.}
\begin{lemma}\label{lem1}
Let $X$ be a Hilbert space, and let
$v\in W^{3,2}([0,T];X)$. For
$\Delta t=t_{n+1}-t_n,$
the following estimate holds:
\[
\begin{aligned}
&
\|v(t_{n+1})-v(t_n)
-\frac{\Delta t}{2}
\left(
\partial_t v(t_{n+1})
+\partial_t v(t_n)
\right) \|_X^2
\le
C(\Delta t)^5
\int_{t_n}^{t_{n+1}}
\left\|
\partial_{ttt}v(s)
\right\|_X^2\,ds,
\end{aligned}
\]
where $C>0$ is independent of $\Delta t$.
\end{lemma}

\begin{proof}
{Because $v\in W^{3,2}(t_n,t_{n+1};X)$, the following identity holds as a Bochner integral in $X$:}
\[
{v(t_{n+1})-v(t_n)-\frac{\Delta t}{2}
\bigl(\partial_tv(t_{n+1})+\partial_tv(t_n)\bigr)
=-\frac12\int_{t_n}^{t_{n+1}}(s-t_n)(t_{n+1}-s)\partial_{ttt}v(s)\,ds.}
\]
{This is the integral-remainder formula for the trapezoidal rule applied to $\partial_tv$; it avoids any pointwise mean-value assertion for a Hilbert-space-valued function. The Cauchy--Schwarz inequality and}
\[
{\int_{t_n}^{t_{n+1}}(s-t_n)^2(t_{n+1}-s)^2\,ds=\frac{(\Delta t)^5}{30}}
\]
{give the stated estimate, with $C=1/120$.}
\end{proof}

{We first estimate the difference between the predicted pressure $\widetilde{p}^{n+1}$ and the corrected pressure $p^{n+1}$. The estimate is used in Theorem~\ref{thm2} and shows that the correction generated inside Algorithm~\ref{al1} is a higher-order perturbation. It is a local predictor--corrector estimate; it does not prove convergence of the distinct recurrence obtained by deleting Step~3 at every time level.}
\begin{theorem}\label{thm1}
{Assume that the exact solution is sufficiently regular, that \eqref{infsup-c} holds with constant $\widetilde{\beta}>0$, that the startup bounds following \eqref{startup-quantities} hold, and that $\lambda\geq\frac{20\mu}{\widetilde{\beta}^2}$. Let $\widetilde{p}^{n+1}$ and $p^{n+1}$ be the predicted and corrected pressures produced by the time-discrete flow-first scheme. Then there exists a constant $C>0$, independent of $\Delta t$, $c_0$, $\lambda$, and $\alpha$ (but possibly dependent on $T$, $\mu$, and $\widetilde{\beta}$), such that, for all $N\geq2$,}
    \begin{align}\label{lastet}
        &\sum_{n=2}^N \left\|p^{n+1}-\widetilde{p}^{n+1}\right\|_{\mathcal{Q}}^2  
        + \frac{\Delta t}{2}\sum_{n=2}^N
        \left\|p^{n+1}-\widetilde{p}^{n+1}\right\|_{\mathcal{B}}^2
         \\
        \leq\;& C(\Delta t)^5\int_0^T\!\left(
        \left\|\partial_{ttt}\boldsymbol{u}\right\|_1^2
        + \frac{1}{\lambda}\left\|\partial_{ttt}\xi\right\|_0^2
        + \left(\frac{\alpha^2}{\lambda}+c_0\right)
        \left\|\partial_{ttt}p\right\|_0^2
        \right)ds+{C\mathcal S_{\mathrm{st}}}.\notag
    \end{align}
{Moreover,}
        \begin{align}
        & \left\|e_p^{N+1}\right\|_{\mathcal{B}}^2 \notag
        \leq\ C(\Delta t)^4\int_0^T\!\left(
        \left\|\partial_{ttt}\boldsymbol{u}\right\|_1^2
        + \frac{1}{\lambda}\left\|\partial_{ttt}\xi\right\|_0^2
        + \left(\frac{\alpha^2}{\lambda}+c_0\right)
        \left\|\partial_{ttt}p\right\|_0^2
        \right)ds+{C(\Delta t)^{-1}\mathcal S_{\mathrm{st}}}.
    \end{align}
\end{theorem}

\begin{proof}
{Taking the difference of \eqref{s61} between time levels $n+1$ and $n$ and choosing $\boldsymbol{v}=De_{\boldsymbol{u}}^{n+1}$ gives}
		\begin{align}\label{s7}
		\mathcal{A} \left(De_{\boldsymbol{{u}}}^{n+1}, De_{\boldsymbol{u}}^{n+1} \right)- \mathcal{D} \left(De_{\boldsymbol{u}}^{n+1}, De_{{\xi}}^{n+1} \right) = 0  .
        \end{align}
{Choosing $\phi=De_{\xi}^{n+1}$ in \eqref{t2need} and adding \eqref{s7} yields}
    \begin{align}  \label{etotal1}
		&\mathcal{A} \left(De_{\boldsymbol{{u}}}^{n+1}, De_{\boldsymbol{u}}^{n+1} \right) + \mathcal{S} \left(De_{{\xi}}^{n+1}, De_{\xi}^{n+1} \right)  -\mathcal{C} \left(  De_p^{n+1}, De_{\xi}^{n+1} \right) \\
=&  -\mathcal{D}  \left(\Delta t \frac{\partial_t \boldsymbol{u}(t_{n+1})+\partial_t \boldsymbol{u}(t_{n})}{2}-(\boldsymbol{u}(t_{n+1})-\boldsymbol{u}(t_{n})) ,De_{\xi}^{n+1} \right) \notag \\
    &  - \mathcal{S}  \left(\Delta t \frac{\partial_t \xi(t_{n+1})+\partial_t \xi(t_{n})}{2}-(\xi(t_{n+1})-\xi(t_{n})) ,De_{\xi}^{n+1} \right)\notag \\
    &+ \mathcal{C}  \left(  \Delta t \frac{\partial_t p(t_{n+1})+\partial_t p(t_{n})}{2}-(p(t_{n+1})-p(t_{n})) ,De_{\xi}^{n+1}  \right)\notag \\
    & -\mathcal{C}  \left(  \widetilde{p}^{n+1}-p^{n+1} ,De_{\xi}^{n+1} \right)\notag.\end{align}
{Choosing $\psi=\Delta t\,De_p^{n+1}$ in \eqref{et1} and using the definitions of $\mathcal{Q}$, $\mathcal{S}$, and $\mathcal{C}$ gives}
	\begin{equation}\label{etotal2}
		\begin{aligned}
			& \mathcal{Q} \left({De_{p}^{n+1}}, De_{p}^{n+1} \right) - \mathcal{C} \left(   {D e_\xi^{n+1}} ,  De_p^{n+1} \right)
			+ {{\Delta t \mathcal{B} (e_{p}^{n+1/2}, De_p^{n+1})}} \\
            =&-\mathcal{Q} \left( \Delta t \frac{ \partial_t p(t_{n+1})+\partial_t p(t_{n})}{2}-(p(t_{n+1})-p(t_{n})),De_p^{n+1}  \right) \\
            &+  \mathcal{C} \left(  \Delta t \frac{\partial_t \xi(t_{n+1})+\partial_t \xi(t_{n})}{2}- ( \xi(t_{n+1})-\xi(t_{n})) ,De_p^{n+1}  \right)\\
            =& -c_0 \left( \Delta t \frac{ \partial_t p(t_{n+1})+\partial_t p(t_{n})}{2} -({p(t_{n+1})-p(t_{n})}), De_p^{n+1} \right)\\
           & - \mathcal{C} \left( \Delta t \frac{ \partial_t p(t_{n+1})+\partial_t p(t_{n})}{2} -({p(t_{n+1})-p(t_{n})}), \alpha De_p^{n+1} \right)\\
            &+ \mathcal{S} \left(   \Delta t \frac{\partial_t \xi(t_{n+1})+\partial_t \xi(t_{n})}{2} -({\xi(t_{n+1})-\xi(t_{n})} ), \alpha De_p^{n+1} \right).
		\end{aligned}
	\end{equation}
{Choosing $\psi=p^{n+1}-\widetilde{p}^{n+1}$ in \eqref{s3} gives}
		\begin{align}\label{se3}
			&\mathcal{Q} \left({{p}^{n+1}-\widetilde{p}^{n+1}}, p^{n+1}-\widetilde{p}^{n+1} \right) 
			+ \Delta t    \mathcal{B} \left(\frac{{p}^{n+1}-\widetilde{p}^{n+1}}{2}, p^{n+1}-\widetilde{p}^{n+1} \right) \\
            = & \mathcal{C} \left(   B(\xi^{n+1}) , p^{n+1}-\widetilde{p}^{n+1}  \right) \notag \\
        =&\mathcal{C} \left(  B(\xi(t_{n+1})) , p^{n+1}-\widetilde{p}^{n+1}  \right) - \mathcal{C} \left(   B(e_\xi^{n+1}) , p^{n+1}-\widetilde{p}^{n+1}  \right) .\notag
    \end{align}
{Observe that}
\begin{align}\notag
    & B(\xi(t_{n+1})) =\xi(t_{n+1})-3\xi(t_{n})+3\xi(t_{n-1})-\xi(t_{n-2}),\\
&B(e_\xi^{n+1})=e_\xi^{n+1}-3e_\xi^{n}+3e_\xi^{n-1}-e_\xi^{n-2}=D^2e_\xi^{n+1}-D^2e_\xi^{n}, \notag
\end{align}
{and that}
\begin{align*}
\frac{1}{\lambda} \left(
     \left\| \alpha De_p  \right\|^2 + \left\| De_\xi \right\|^2 -2\left( \alpha De_p,De_\xi  \right) \right)&=    \frac{1}{\lambda} \left( \alpha De_p-De_\xi,   \alpha De_p-De_\xi\right)\\
     &=\left\| \alpha De_p-De_\xi \right\|_{\mathcal{S}}^2
     .
\end{align*}
{Summing \eqref{etotal1}, \eqref{etotal2}, and \eqref{se3} over the valid multistep range $n=2,3,\ldots,N$ gives}
\begin{align} 
   & \sum_{n=2}^N \left[ \left\| De_{\boldsymbol{{u}}}^{n+1} \right\|_{\mathcal{A}}^2 + \left\|De_p^{n+1} \right\|_{c_0}^2+\left\|\alpha De_p^{n+1}-De_\xi^{n+1} \right\|_{\mathcal{S}}^2 \right]\notag  \\
   &+ \frac{ \Delta t}{2}\left\|  e_p^{N+1} \right\|_{\mathcal{B}}^2+\sum_{n=2}^N \left\| {p}^{n+1}-\widetilde{p}^{n+1} \right\|^2_{\mathcal{Q}} \label{totalI} \\
   &+ \frac{ \Delta t}{2} \sum_{n=2}^N\left\| {p}^{n+1}-\widetilde{p}^{n+1} \right\|^2_{\mathcal{B}} \notag \\
   =& I_1+\cdots+I_6+{\frac{\Delta t}{2}\|e_p^2\|_{\mathcal B}^2}, \notag
\end{align}
{where $I_1,\ldots,I_6$ denote the six consistency and coupling terms on the right-hand side. Taylor expansion, the Cauchy--Schwarz and Young inequalities, the definitions of the bilinear forms, and Lemma~\ref{lem1} give}
\begin{align}
 \notag  I_1&=\sum_{n=2}^N   - \mathcal{D} \left(\Delta t \frac{\partial_t \boldsymbol{u}(t_{n+1})+\partial_t \boldsymbol{u}(t_{n})}{2}-(\boldsymbol{u}(t_{n+1})-\boldsymbol{u}(t_{n})) ,De_{\xi}^{n+1}  \right) \\
    &\leq \delta_1 \sum_{n=2}^N\left\|De_{\xi}^{n+1}\right\|_{0}^2+\frac{C}{\delta_1}(\Delta t)^5 \int_0^T\left\|\partial_{t t t} \boldsymbol{u}\right\|_{1}^2 d s.\notag
\end{align}
\begin{align}
\notag    I_2&=\sum_{n=2}^N \mathcal{S} \left(   \Delta t \frac{\partial_t \xi(t_{n+1})+\partial_t \xi(t_{n})}{2}-(\xi(t_{n+1})-\xi(t_{n})),\alpha De_p^{n+1}-De_\xi^{n+1} \right)\\
    & \leq \frac{\delta_2}{2} \sum_{n=2}^N \left\|\alpha De_p^{n+1}-De_{\xi}^{n+1}\right\|_{\mathcal{S}}^2  +\frac{C}{\delta_2\lambda}(\Delta t)^5 \int_0^T\left\|\partial_{t t t} \xi\right\|_{0}^2 d s.\notag
\end{align}
\begin{align}
    I_3=&-\sum_{n=2}^N \mathcal{C}  \left(  \Delta t \frac{\partial_t p(t_{n+1})+\partial_t p(t_{n})}{2} -(p(t_{n+1})-p(t_{n})) ,\alpha De_p^{n+1}-De_{\xi}^{n+1}  \right)\notag\\
    &-\sum_{n=2}^N\left( c_0\left(  \Delta t \frac{\partial_t p(t_{n+1})+\partial_t p(t_{n})}{2}-({p(t_{n+1})-p(t_n)}) \right), De_p^{n+1} \right)\notag\\
\leq & \frac{\delta_3}{2} \sum_{n=2}^N \left\|\alpha De_p^{n+1}-De_{\xi}^{n+1}\right\|_{\mathcal{S}}^2 +\delta_4\sum_{n=2}^N \left\|De_p^{n+1}\right\|_{c_0}^2 \notag \\
& +C \left( \frac{\alpha^2}{\delta_3 \lambda}+ \frac{c_0}{\delta_4} \right)(\Delta t)^5 \int_0^T\left\|\partial_{t t t} p\right\|_{0}^2 d s  . \notag
\end{align}
{For $I_4$,}
\begin{align}
       I_4&= \sum_{n=2}^N - \mathcal{C} \left(  \widetilde{p}^{n+1}-p^{n+1},De_{\xi}^{n+1} \right)\notag\\
       &\leq \sum_{n=2}^N \frac{\delta_5\alpha^2}{2\lambda} \left\| \widetilde{p}^{n+1}-p^{n+1}\right\|_0^2+\sum_{n=2}^N \frac{1}{2\lambda\delta_5} \left\| De_\xi^{n+1}\right\|_0^2. \notag
\end{align}
{The definition of $B(\cdot)$, Taylor expansion, and the Cauchy--Schwarz and Young inequalities yield}
\begin{align}
       I_5&=\sum_{n=2}^N \mathcal{C} \left(  B(\xi(t_{n+1})) , p^{n+1}-\widetilde{p}^{n+1}  \right),\notag \\
        & \leq \frac{\delta_6}{2} \sum_{n=2}^N \frac{\alpha^2}{\lambda}\left\|p^{n+1}-\widetilde{p}^{n+1} \right\|_{0}^2  +\frac{C}{\delta_6\lambda}(\Delta t)^5 \int_0^T\left\|\partial_{t t t} \xi\right\|_{0}^2 d s.\notag
\end{align}
\begin{align}
       I_6&=\sum_{n=2}^N -\mathcal{C} \left(   B(e_\xi^{n+1}) , p^{n+1}-\widetilde{p}^{n+1}  \right)\notag\\
       &\leq \sum_{n=2}^N \left| \left( \frac{\alpha}{\lambda}  (D^2e_\xi^{n+1}-D^2e_\xi^{n}  ), p^{n+1}-\widetilde{p}^{n+1}  \right)\ \right| \notag \\
    &\leq \sum_{n=2}^N   \frac{1}{2\lambda \delta_7}  \left\| D^2e_\xi^{n+1}-D^2e_\xi^{n}  \right\|^2_0+ \frac{\alpha^2\delta_7}{2\lambda}\left\| p^{n+1}-\widetilde{p}^{n+1}  \right\|_0^2   . \notag
\end{align}
{Substituting these bounds into \eqref{totalI} gives}
\begin{align}
   &\notag  \sum_{n=2}^N \left[ \left\| De_{\boldsymbol{{u}}}^{n+1} \right\|_{\mathcal{A}}^2 + \left\|De_p^{n+1} \right\|_{c_0}^2+ \left\|\alpha De_p^{n+1}-De_\xi^{n+1} \right\|_{\mathcal{S}}^2 \right]\\
   &\label{lasterror}+ \frac{ \Delta t}{2}\left\|  e_p^{N+1} \right\|_{\mathcal{B}}^2+ \sum_{n=2}^N \left\| {p}^{n+1}-\widetilde{p}^{n+1} \right\|^2_{\mathcal{Q}}  + \frac{ \Delta t}{2} \sum_{n=2}^N\left\|  {p}^{n+1}-\widetilde{p}^{n+1} \right\|^2_{\mathcal{B}}\\
    \leq  &\notag  \underbrace{ \delta_1 \sum_{n=2}^N\left\|De_{\xi}^{n+1}\right\|_{0}^2 }_{T_1}+ \underbrace{ \frac{\delta_2+\delta_3}{2} \sum_{n=2}^N  \left\|\alpha De_p^{n+1}-De_{\xi}^{n+1}\right\|_{\mathcal{S}}^2}_{T_2}+ \underbrace{ \delta_4\sum_{n=2}^N \left\|De_p^{n+1}\right\|_{c_0}^2}_{T_3}\\
       &\notag + \underbrace{ \sum_{n=2}^N \frac{1}{2\lambda\delta_5} \left\| De_\xi^{n+1}\right\|_0^2}_{T_4} + \underbrace{ \frac{\delta_5+\delta_6+\delta_7}{2} \sum_{n=2}^N \frac{\alpha^2}{\lambda}\left\|p^{n+1}-\widetilde{p}^{n+1} \right\|_{0}^2 }_{T_5}  \\
       &+\underbrace{ \sum_{n=2}^N   \frac{1}{2\lambda \delta_7}  \left\| D^2e_\xi^{n+1}-D^2e_\xi^{n}  \right\|^2_0 }_{T_6}+\frac{C}{\delta_1}(\Delta t)^5 \int_0^T\left\|\partial_{t t t} \boldsymbol{u}\right\|_{1}^2 d s \notag \\
       &+\frac{C}{\delta_2\lambda}(\Delta t)^5 \int_0^T\left\|\partial_{t t t} \xi\right\|_{0}^2 d s  +C \left( \frac{\alpha^2}{\delta_3 \lambda} + \frac{c_0}{\delta_4} \right)(\Delta t)^5 \int_0^T\left\|\partial_{t t t} p\right\|_{0}^2 d s \notag  \\
       &+\frac{C}{\delta_6\lambda}(\Delta t)^5 \int_0^T\left\|\partial_{t t t} \xi\right\|_{0}^2 d s
       +{\frac{\Delta t}{2}\|e_p^2\|_{\mathcal B}^2}.\notag
\end{align}
	{The inf-sup condition \eqref{infsup-c} implies}
		\begin{align*}
\widetilde{\beta}\left\|De_{\xi}^{n+1}\right\|_{0} & \leq \sup _{\boldsymbol{v} \in \boldsymbol{V}} \frac{ \mathcal{D} \left(\boldsymbol{v}, De_{\xi}^{n+1}\right)}{\left\|\boldsymbol{v}\right\|_{1}}\\
    &=\sup _{\boldsymbol{v} \in \boldsymbol{V}} \frac{\mathcal{A} \left(De_{\boldsymbol{u}}^{n+1}, \boldsymbol{v}\right)}{\left\|\boldsymbol{v}\right\|_{1}} \leq \sqrt{2\mu} \left\|    De_{\boldsymbol{u}}^{n+1} \right\|_{\mathcal{A}}.
		\end{align*}
{and hence}
\begin{align}\label{inf-supt}
    \left\|De_{\xi}^{n+1}\right\|^2_{0} \leq  \frac{2\mu}{\widetilde{\beta}^2} \left\|    De_{\boldsymbol{u}}^{n+1} \right\|_{\mathcal{A}}^2.
\end{align}
{We now choose $\delta_1,\ldots,\delta_7$ so that $T_1,\ldots,T_6$ can be absorbed into the left-hand side.}

For $T_1$, we have
\begin{align}\label{delta1}
    T_1=\delta_1 \sum_{n=2}^N\left\|D e_{\xi}^{n+1}\right\|_0^2 \leq \frac{2 \mu \delta_1}{\widetilde{\beta}^2} \sum_{n=2}^N\left\|D e_{\boldsymbol{u}}^{n+1}\right\|_{\mathcal{A}}^2.
\end{align}
{The terms $T_2$ and $T_3$ in \eqref{lasterror} are controlled provided that}
\begin{align*}
   \frac{\delta_2+\delta_3}{2}<1 ,\quad \delta_4 <1.
\end{align*}
{For $T_4$, \eqref{inf-supt} gives}
\begin{align}\label{delta5}
   T_4= \frac{1}{2 \lambda \delta_5} \sum_{n=2}^N\left\|D e_{\xi}^{n+1}\right\|_0^2 \leq \frac{\mu}{\lambda \widetilde{\beta}^2 \delta_5} \sum_{n=2}^N\left\|D e_{\boldsymbol{u}}^{n+1}\right\|_{\mathcal{A}}^2.
\end{align}
{Because $\frac{\alpha^2}{\lambda}\|\cdot\|_0^2\leq\|\cdot\|_{\mathcal{Q}}^2$, the term $T_5$ is controlled if}
\begin{align} \label{delta567}
    \delta_5+\delta_6+\delta_7  < 2.
\end{align}
{For $T_6$, the weighted Cauchy--Schwarz inequality and reindexing yield}
\begin{align*}
T_6
&\leq \frac{1}{2\lambda\delta_7}\sum_{n=2}^N
\left(4\|De_\xi^{n+1}\|_0^2+8\|De_\xi^n\|_0^2+4\|De_\xi^{n-1}\|_0^2\right)\\
&\leq \frac{8}{\lambda\delta_7}\sum_{n=2}^N\|De_\xi^{n+1}\|_0^2
+{\frac{6}{\lambda\delta_7}\|De_\xi^2\|_0^2
+\frac{2}{\lambda\delta_7}\|De_\xi^1\|_0^2}\\
&\leq \frac{16\mu}{\widetilde{\beta}^2\lambda\delta_7}
\sum_{n=2}^N\|De_{\boldsymbol{u}}^{n+1}\|_{\mathcal A}^2
+{C\mathcal S_{\mathrm{st}}}.
\end{align*}
{Thus the previously omitted boundary contributions at the startup levels are retained explicitly and are controlled by \eqref{startup-quantities}; the final inequality uses \eqref{inf-supt}.}
{Combining \eqref{delta1} and \eqref{delta5}, the absorption of $T_1$, $T_4$, and $T_6$ requires}
\begin{align*}
    \frac{2 \mu \delta_1}{\widetilde{\beta}^2}+\frac{\mu}{\lambda \widetilde{\beta}^2 \delta_5}+\frac{16 \mu}{\lambda \widetilde{\beta}^2 \delta_7} \leq 1.
\end{align*}
{One admissible choice is}
\begin{align*}
    \delta_1 \leq  \frac{\widetilde{\beta}^2}{8\mu},\quad \delta_5 = \frac{4\mu}{\lambda \widetilde{\beta}^2},\quad \delta_7=\frac{32\mu}{\lambda \widetilde{\beta}^2}.
\end{align*}
{With $\delta_6=\frac{1}{10}$, condition \eqref{delta567} reduces to $\delta_5+\delta_7<\frac{19}{10}$. Moreover, retaining $\frac{1}{20}$ of the budget in \eqref{delta567} on the left-hand side contributes the positive term $\frac{1}{20}\frac{\alpha^2}{\lambda}\sum_{n=2}^N\|p^{n+1}-\widetilde{p}^{n+1}\|_0^2$. For $\delta_5=\frac{4\mu}{\lambda\widetilde{\beta}^2}$ and $\delta_7=\frac{32\mu}{\lambda\widetilde{\beta}^2}$, we have}
\begin{align*}
     \delta_5+\delta_7= \frac{36\mu}{\lambda \widetilde{\beta}^2} \leq \frac{9}{5}, \quad \text{i.e., } \frac{20\mu}{\widetilde{\beta}^2} \leq \lambda.
\end{align*}
{Using $\frac{\lambda}{\mu}=\frac{2\nu}{1-2\nu}$, this condition is equivalent to}
$
\nu \geq \frac{10}{20 + \widetilde{\beta}^2},$
{It is satisfied for sufficiently large Poisson ratio $\nu$ and, in particular, in the nearly incompressible limit $\nu\to\frac12$. This lower bound is a substantial analytical assumption involving the domain-dependent inf-sup constant; the numerical examples are not claimed to verify it unless $\widetilde{\beta}$ is independently estimated. Consequently,}
\begin{align}
   & \label{laste} \sum_{n=2}^N \left\| {p}^{n+1}-\widetilde{p}^{n+1} \right\|^2_{\mathcal{Q}}  + \frac{ \Delta t}{2} \sum_{n=2}^N\left\|  {p}^{n+1}-\widetilde{p}^{n+1} \right\|^2_{\mathcal{B}}+\frac{ \Delta t}{2}  \left\|  e_p^{N+1} \right\|_{\mathcal{B}}^2\\
    \leq  \notag & {C} (\Delta t)^5 \int_0^T\left( \left\|\partial_{t t t} \boldsymbol{u}\right\|_{1}^2  +\frac{1}{\lambda} \left\|\partial_{t t t} \xi\right\|_{0}^2  \right. \left. + \left( \frac{\alpha^2}{ \lambda} + {c_0} \right) \left\|\partial_{t t t} p\right\|_{0}^2 \right) d s+{C\mathcal S_{\mathrm{st}}}. \notag
\end{align}
\end{proof}

\begin{theorem}\label{thm2}
  {Under the assumptions of Theorem~\ref{thm1}, let $(\boldsymbol{u}^{n+1},p^{n+1},\xi^{n+1})$ be the time-discrete flow-first solution and $(\boldsymbol{u}(t_{n+1}),p(t_{n+1}),\xi(t_{n+1}))$ the exact solution. Assume additionally that $0<\Delta t\leq1/2$. Then there exists a constant $C>0$, independent of $\Delta t$, $c_0$, $\lambda$, and $\alpha$ under the stated lower bound on $\lambda$ (but possibly dependent on $T$, $\mu$, and $\widetilde{\beta}$), such that, for all $N\geq2$,}
    \begin{align}\label{gronwall_result}
   \left\|e_{\boldsymbol{u}}^{N+1}\right\|_{\mathcal{A}}^2
        +\left\|\alpha e_p^{N+1}-e_{\xi}^{N+1}\right\|_{\mathcal{S}}^2
        +\left\|e_p^{N+1}\right\|_{c_0}^2
        +\Delta t\left\|e_p^{N+1}\right\|_{\mathcal{B}}^2
        \leq {C\bigl((\Delta t)^4\mathcal{R}+\mathcal E_{\mathrm{st}}+(\Delta t)^{-1}\mathcal S_{\mathrm{st}}\bigr)},
    \end{align}
 {where}
    \begin{align*}
        \mathcal{R} := \int_0^T\!\left(
        \left\|\partial_{ttt}\boldsymbol{u}\right\|_1^2
        + \frac{1}{\lambda}\left\|\partial_{ttt}\xi\right\|_0^2
        + \left(\frac{\alpha^2}{\lambda}+c_0\right)
        \left\|\partial_{ttt}p\right\|_0^2
        \right)ds.
    \end{align*}
{Under the startup bounds following \eqref{startup-quantities}, the flow-first scheme is therefore second-order accurate in time:}
    \begin{align*}
        \left\|e_{\boldsymbol{u}}^{N+1}\right\|_{\mathcal{A}}
        +\left\|\alpha e_p^{N+1}-e_{\xi}^{N+1}\right\|_{\mathcal{S}}
        +\left\|e_p^{N+1}\right\|_{c_0}
        \leq C(\Delta t)^2\,\mathcal{R}^{1/2}.
    \end{align*}
\end{theorem}
\begin{proof}
{Choosing $\boldsymbol{v}=De_{\boldsymbol{u}}^{n+1}$ in \eqref{s61} gives}
    		\begin{align}\label{err1}
		\mathcal{A} \left(e_{\boldsymbol{{u}}}^{n+1}, De_{\boldsymbol{u}}^{n+1} \right)- \mathcal{D} \left(De_{\boldsymbol{u}}^{n+1}, e_{{\xi}}^{n+1} \right) = 0  .
        \end{align}
{Choosing $\phi=e_{\xi}^{n+1}$ in \eqref{t2need} gives}
        \begin{align} \label{err2}
		&\mathcal{D} \left(De_{\boldsymbol{{u}}}^{n+1}  , e_{\xi}^{n+1} \right) + \mathcal{S} \left(De_{{\xi}}^{n+1}, e_{\xi}^{n+1} \right)  -\mathcal{C} \left(  De_p^{n+1}, e_{\xi}^{n+1} \right)\\
=&  -\mathcal{D}  \left(\Delta t \frac{\partial_t \boldsymbol{u}(t_{n+1})+\partial_t \boldsymbol{u}(t_{n})}{2}-(\boldsymbol{u}(t_{n+1})-\boldsymbol{u}(t_{n})) ,e_{\xi}^{n+1}  \right) \notag \\
    &  - \mathcal{S}  \left(\Delta t \frac{\partial_t \xi(t_{n+1})+\partial_t \xi(t_{n})}{2}-(\xi(t_{n+1})-\xi(t_{n})) ,e_{\xi}^{n+1}  \right)\notag \\
    &+ \mathcal{C}  \left(  \Delta t \frac{\partial_t p(t_{n+1})+\partial_t p(t_{n})}{2} -(p(t_{n+1})-p(t_{n})) , e_{\xi}^{n+1}  \right)\notag \\
    & -\mathcal{C}  \left(  \widetilde{p}^{n+1}-p^{n+1} ,e_{\xi}^{n+1} \right)\notag.
\end{align}
{Choosing $\psi=\Delta t\,e_p^{n+1}$ in \eqref{et1} gives}
	\begin{equation}\label{err3}
		\begin{aligned}
			& \mathcal{Q} \left({De_{p}^{n+1}}, e_{p}^{n+1} \right) - \mathcal{C} \left(   {D e_\xi^{n+1}} ,  e_p^{n+1} \right)
			+ \Delta t \mathcal{B} (e_{p}^{n+1/2}, e_p^{n+1}) \\
            =& -c_0 \left( \Delta t  \frac{ \partial_t p(t_{n+1})+\partial_t p(t_{n})}{2} -({p(t_{n+1})-p(t_{n})}), e_p^{n+1} \right)\\
           & - \mathcal{C} \left( \Delta t \frac{ \partial_t p(t_{n+1})+\partial_t p(t_{n})}{2}-({p(t_{n+1})-p(t_{n})}), \alpha e_p^{n+1} \right)\\
            &+ \mathcal{S} \left(   \Delta t \frac{ \partial_t \xi(t_{n+1})+\partial_t \xi(t_{n})}{2}-({\xi(t_{n+1})-\xi(t_{n})} ), \alpha e_p^{n+1} \right).
		\end{aligned}
	\end{equation}
{Adding \eqref{err1}--\eqref{err3} and summing over $n=2,\ldots,N$ yields}
\begin{align}\label{lasterrortotal}
    &\sum_{n=2}^N \mathcal{A}\left(e_{\boldsymbol{u}}^{n+1}, De_{\boldsymbol{u}}^{n+1}\right)
    + \sum_{n=2}^N \mathcal{S}\left(De_{\xi}^{n+1}, e_{\xi}^{n+1}\right)
    - \sum_{n=2}^N \mathcal{C}\left(De_p^{n+1}, e_{\xi}^{n+1}\right)  \\
    &+ \sum_{n=2}^N \mathcal{Q}\left(De_p^{n+1}, e_p^{n+1}\right)
    - \sum_{n=2}^N \mathcal{C}\left(De_{\xi}^{n+1}, e_p^{n+1}\right)
    + \Delta t \sum_{n=2}^N \mathcal{B}\left(e_p^{n+1/2}, e_p^{n+1}\right) \notag \\
    = &\tilde{I}_1+\tilde{I}_2+\tilde{I}_3+\tilde{I}_4,\notag
\end{align}
{where}
\begin{align}
 \notag  \tilde{I}_1&=\sum_{n=2}^N   - \mathcal{D} \left(\Delta t \frac{\partial_t \boldsymbol{u}(t_{n+1})+\partial_t \boldsymbol{u}(t_{n})}{2} -(\boldsymbol{u}(t_{n+1})-\boldsymbol{u}(t_{n})) ,e_{\xi}^{n+1}  \right) \\
    &\leq \delta_1 \Delta t \sum_{n=2}^N\left\|e_{\xi}^{n+1}\right\|_{0}^2+\frac{C}{\delta_1}(\Delta t)^4 \int_0^T\left\|\partial_{t t t} \boldsymbol{u}\right\|_{1}^2 d s.\notag
\end{align}
\begin{align}
\notag    \tilde{I}_2&=\sum_{n=2}^N \mathcal{S} \left(   \Delta t \frac{ \partial_t \xi(t_{n+1})+\partial_t \xi(t_{n})}{2}-({\xi(t_{n+1})-\xi(t_n)} ),\alpha e_p^{n+1}-e_\xi^{n+1} \right)\\
    & \leq {\delta_2} \Delta t \sum_{n=2}^N \left\|\alpha e_p^{n+1}-e_{\xi}^{n+1}\right\|_{\mathcal{S}}^2  +\frac{C}{\delta_2\lambda}(\Delta t)^4 \int_0^T\left\|\partial_{t t t} \xi\right\|_{0}^2 d s.\notag
\end{align}
\begin{align}
    \tilde{I}_3=&-\sum_{n=2}^N \mathcal{C}  \left(  \Delta t \frac{ \partial_t p(t_{n+1})+\partial_t p(t_{n})}{2}-(p(t_{n+1})-p(t_{n})) ,\alpha e_p^{n+1}-e_{\xi}^{n+1}  \right)\notag\\
    &-\sum_{n=2}^N\left( c_0\left(  \Delta t \frac{ \partial_t p(t_{n+1})+\partial_t p(t_{n})}{2}-({p(t_{n+1})-p(t_n)}) \right), e_p^{n+1} \right)\notag\\
\leq & {\delta_3} \Delta t \sum_{n=2}^N \left\|\alpha e_p^{n+1}-e_{\xi}^{n+1}\right\|_{\mathcal{S}}^2 +\delta_4 \Delta t \sum_{n=2}^N \left\|e_p^{n+1}\right\|_{c_0}^2 \notag \\
& +C \left( \frac{\alpha^2}{\delta_3 \lambda}+ \frac{c_0}{\delta_4} \right)(\Delta t)^4 \int_0^T\left\|\partial_{t t t} p\right\|_{0}^2 d s  . \notag
\end{align}

\begin{align}
       \tilde{I}_4&= \sum_{n=2}^N - \mathcal{C} \left(  \widetilde{p}^{n+1}-p^{n+1},e_{\xi}^{n+1} \right)\notag\\
       &\leq \sum_{n=2}^N \frac{C\alpha^2}{\delta_5\lambda^2\Delta t} \left\| \widetilde{p}^{n+1}-p^{n+1}\right\|_0^2+\sum_{n=2}^N {\delta_5\Delta t} \left\| e_\xi^{n+1}\right\|_0^2. \notag
\end{align}
{By the definitions of the bilinear forms, the second through fifth terms on the left-hand side of \eqref{lasterrortotal} can be rewritten as}
\begin{align*}
    &\mathcal{S}\!\left(De_{\xi}^{n+1}, e_{\xi}^{n+1}\right)
    + \mathcal{Q}\!\left(De_p^{n+1}, e_p^{n+1}\right)
    - \mathcal{C}\!\left(De_p^{n+1}, e_{\xi}^{n+1}\right)
    - \mathcal{C}\!\left(De_{\xi}^{n+1}, e_p^{n+1}\right)\\
    =\;&\mathcal{S}\!\left(\alpha De_p^{n+1}-De_{\xi}^{n+1},\,
    \alpha e_p^{n+1}-e_{\xi}^{n+1}\right)
    + \left(c_0 De_p^{n+1}, e_p^{n+1}\right)
\end{align*}

{Substituting the bounds for $\widetilde{I}_1,\ldots,\widetilde{I}_4$ into \eqref{lasterrortotal}, telescoping from the startup level $t_2$, and moving the initial energy to the right-hand side gives}
\begin{align}\label{lhs_expand2}
    &\frac{1}{2}\left\|e_{\boldsymbol{u}}^{N+1}\right\|_{\mathcal{A}}^2+\frac{1}{2}\left\|\alpha e_p^{N+1}-e_{\xi}^{N+1}\right\|_{\mathcal{S}}^2+\frac{1}{2}\left\|e_p^{N+1}\right\|_{c_0}^2\\
    &+\frac{1}{2}\sum_{n=2}^N\left\|De_{\boldsymbol{u}}^{n+1}\right\|_{\mathcal{A}}^2
    +\frac{1}{2}\sum_{n=2}^N
    \left\|\alpha De_p^{n+1}-De_{\xi}^{n+1}\right\|_{\mathcal{S}}^2
    \notag\\
    &
    +\frac{1}{2}\sum_{n=2}^N\left\|De_p^{n+1}\right\|_{c_0}^2
    +\frac{\Delta t}{4}\left\|e_p^{N+1}\right\|_{\mathcal{B}}^2
    +\Delta t \sum_{n=2}^N\left\|e_p^{n+1/2}\right\|_{\mathcal{B}}^2
    \notag\\
    \leq\;&
   \left( \delta_1+\delta_5 \right) \Delta t\sum_{n=2}^N\left\|e_{\xi}^{n+1}\right\|_0^2
    +\frac{C}{\delta_1}(\Delta t)^4\int_0^T
    \left\|\partial_{ttt}\boldsymbol{u}\right\|_1^2\,ds
    \notag\\
    &+\left( \delta_2+\delta_3 \right) \Delta t\sum_{n=2}^N
    \left\|\alpha e_p^{n+1}-e_{\xi}^{n+1}\right\|_{\mathcal{S}}^2
    +\frac{C}{\delta_2\lambda}(\Delta t)^4\int_0^T
    \left\|\partial_{ttt}\xi\right\|_0^2\,ds
    \notag\\
    &+\delta_4\Delta t\sum_{n=2}^N\left\|e_p^{n+1}\right\|_{c_0}^2
    +C\!\left(\frac{\alpha^2}{\delta_3\lambda}
    +\frac{c_0}{\delta_4}\right)(\Delta t)^4\int_0^T
    \left\|\partial_{ttt}p\right\|_0^2\,ds
    \notag\\
    &+\sum_{n=2}^N\frac{C\alpha^2}{\delta_5 \lambda^2 \Delta t}
    \left\|\widetilde{p}^{n+1}-p^{n+1}\right\|_0^2+{C\mathcal E_{\mathrm{st}}}.
    \notag
\end{align}
{The inf-sup condition}
$
    \|e_{\xi}^{n+1}\|_0^2 \leq \frac{2\mu}{\widetilde{\beta}^2}
    \|e_{\boldsymbol{u}}^{n+1}\|_{\mathcal{A}}^2,
$
{bounds the term $(\delta_1+\delta_5)\Delta t\sum_{n=2}^N\|e_{\xi}^{n+1}\|_0^2$ on the right-hand side of \eqref{lhs_expand2} as follows:}
\begin{align*}
    (\delta_1+\delta_5)\Delta t\sum_{n=2}^N\left\|e_{\xi}^{n+1}\right\|_0^2
    \leq \frac{2\mu(\delta_1+\delta_5)}{\widetilde{\beta}^2}
    \Delta t\sum_{n=2}^N\left\|e_{\boldsymbol{u}}^{n+1}\right\|_{\mathcal{A}}^2.
\end{align*}
{This term can be absorbed into the discrete energy if}
\begin{align*}
    \frac{2\mu(\delta_1+\delta_5)}{\widetilde{\beta}^2} \le \frac{1}{2},
    \quad \text{i.e.,} \quad
    \delta_1 + \delta_5 \le \frac{\widetilde{\beta}^2}{4\mu}.
\end{align*}
{Similarly, the remaining energy terms can be absorbed provided}
\begin{align*}
    \delta_2 + \delta_3 \le \frac{1}{2}, \qquad \delta_4 \le \frac{1}{2}.
\end{align*}
{We choose}
\begin{align*}
    \delta_1 = \delta_5 = \frac{\widetilde{\beta}^2}{8\mu}, 
    \qquad \delta_2 = \delta_3 = \frac{1}{4},
    \qquad \delta_4 = \frac{1}{4},
\end{align*}
{which satisfies all three constraints while retaining a fixed fraction of the left-hand side. For the remaining term involving $\|\widetilde{p}^{n+1}-p^{n+1}\|_0^2$, the inequality $\frac{\alpha^2}{\lambda}\|\cdot\|_0^2\leq\|\cdot\|_{\mathcal{Q}}^2$ implies}
\begin{align*}
    \sum_{n=2}^N\frac{C\alpha^2}{\delta_5\lambda^2\Delta t}
    \left\|\widetilde{p}^{n+1}-p^{n+1}\right\|_0^2
    \leq \frac{C}{\delta_5\lambda\Delta t}
    \sum_{n=2}^N\left\|\widetilde{p}^{n+1}-p^{n+1}\right\|_{\mathcal{Q}}^2.
\end{align*}
{Applying \eqref{laste} then gives}
\begin{align*}
  &  \frac{C}{\delta_5\lambda\Delta t}
    \sum_{n=2}^N\left\|\widetilde{p}^{n+1}-p^{n+1}\right\|_{\mathcal{Q}}^2\\
    \leq &\frac{C}{\delta_5\lambda\Delta t} (\Delta t)^5
    \int_0^T\!\left(
    \left\|\partial_{ttt}\boldsymbol{u}\right\|_1^2
    +\frac{1}{\lambda}\left\|\partial_{ttt}\xi\right\|_0^2
    +\left(\frac{\alpha^2}{\lambda}+c_0\right)
    \left\|\partial_{ttt}p\right\|_0^2
    \right)ds+{\frac{C}{\delta_5\lambda\Delta t}\mathcal S_{\mathrm{st}}}.
\end{align*}
{Define}
\[
{E_j:=\frac12\|e_{\boldsymbol u}^j\|_{\mathcal A}^2
+\frac12\|\alpha e_p^j-e_\xi^j\|_{\mathcal S}^2
+\frac12\|e_p^j\|_{c_0}^2.}
\]
{After absorption, \eqref{lhs_expand2} reduces to}
\begin{align}\label{before_gronwall}
    &\frac{1}{2}\left\|e_{\boldsymbol{u}}^{N+1}\right\|_{\mathcal{A}}^2
    +\frac{1}{2}\left\|\alpha e_p^{N+1}-e_{\xi}^{N+1}\right\|_{\mathcal{S}}^2
    +\frac{1}{2}\left\|e_p^{N+1}\right\|_{c_0}^2
    +\frac{\Delta t}{4}\left\|e_p^{N+1}\right\|_{\mathcal{B}}^2 \notag\\
    \leq\;& \Delta t \sum_{n=2}^N \left[ 
    \frac{1}{2}\left\|e_{\boldsymbol{u}}^{n+1}\right\|_{\mathcal{A}}^2
    + \frac{1}{2}\left\|\alpha e_p^{n+1}-e_{\xi}^{n+1}\right\|_{\mathcal{S}}^2
    + \frac{1}{2}\left\|e_p^{n+1}\right\|_{c_0}^2
    \right] + G,
\end{align}
{where}
\begin{align*}
    G :=\;& {C}(\Delta t)^4  \int_0^T\!\left(
    \left\|\partial_{ttt}\boldsymbol{u}\right\|_1^2
    +\frac{1}{\lambda}\left\|\partial_{ttt}\xi\right\|_0^2
    +\left(\frac{\alpha^2}{\lambda}+c_0\right)
    \left\|\partial_{ttt}p\right\|_0^2
    \right)ds+{C \left( \mathcal E_{\mathrm{st}}+ \frac{\mathcal S_{\mathrm{st}}}{\lambda \Delta t } \right)}.
\end{align*}
{The sum in \eqref{before_gronwall} contains the current energy $E_{N+1}$. Using $\Delta t\leq1/2$, we first move this term to the left to obtain}
\[
{E_{N+1}\leq2\Delta t\sum_{n=2}^{N-1}E_{n+1}+2G.}
\]
{The discrete Gr\"onwall inequality can now be applied without a circular current-level term and yields}
\begin{align}\label{gronwall_result-proof}
&\left\|e_{\boldsymbol{u}}^{N+1}\right\|_{\mathcal{A}}^2
    +\left\|\alpha e_p^{N+1}-e_{\xi}^{N+1}\right\|_{\mathcal{S}}^2
    +\left\|e_p^{N+1}\right\|_{c_0}^2
    +\Delta t\left\|e_p^{N+1}\right\|_{\mathcal{B}}^2\\
    \leq &C(\Delta t)^4\int_0^T\!\left(
    \left\|\partial_{ttt}\boldsymbol{u}\right\|_1^2
    + \frac{1}{\lambda}\left\|\partial_{ttt}\xi\right\|_0^2
    + \left(\frac{\alpha^2}{\lambda}+c_0\right)\left\|\partial_{ttt}p\right\|_0^2
    \right)ds+{ C \left( \mathcal E_{\mathrm{st}}+\frac{\mathcal S_{\mathrm{st}}}{\lambda \Delta t }\right) }.\notag
\end{align}

\end{proof}

\subsection{\texorpdfstring{{Mechanics-First Splitting Scheme}}{Mechanics-First Splitting Scheme}}
{We now reverse the order of the subproblems for $n\geq2$: the mechanics solve precedes the flow solve. Besides its formally second-order consistent stabilized formulation, this ordering admits a Schur-complement reduction to a pressure recurrence. We use that reduction below to prove a second-order temporal error estimate under an explicit normalized coupling condition.}

	{\textbf{Step 1 (displacement and total-pressure prediction).}}
   {Given $(\boldsymbol{u}^{n},\xi^{n})\in\boldsymbol{V}\times W$ and $p^{n},p^{n-1},p^{n-2}\in M$, find $(\widetilde{\boldsymbol{u}}^{n+1},\widetilde{\xi}^{n+1})\in\boldsymbol{V}\times W$ such that}
	\begin{align}
			\mathcal{A} (\boldsymbol{\widetilde{u}}^{n+1/2}, \boldsymbol{v})- \mathcal{D} \left(\boldsymbol{v}, \widetilde{\xi}^{n+1/2} \right) &= (\boldsymbol{f}^{n+1/2}, \boldsymbol{v}) +  \langle \boldsymbol{f}^{n+1/2}_1, \boldsymbol{v}\rangle_{\Gamma_t},\quad{\forall\boldsymbol v\in\boldsymbol V},\\
			\mathcal{D} \left(\boldsymbol{\widetilde{u}}^{n+1}-\boldsymbol{{u}}^{n}, \phi \right) + \mathcal{S} (\widetilde{\xi}^{n+1}-{\xi}^{n}, \phi) &=  \mathcal{C} \left(  {A} ({p}^{n}), \phi \right),\quad {\forall\phi\in W}.
	\end{align}

	{\textbf{Step 2 (pressure update).}}
    {Given $\widetilde{\xi}^{n+1}\in W$ and $p^n\in M$, find $p^{n+1}\in M$ such that}
	\begin{equation}
		\begin{aligned}
			\mathcal{Q}(\frac{{p}^{n+1}-p^n}{\Delta t}, \psi) - \mathcal{C} \left(   \frac{ \widetilde{\xi}^{n+1}-\xi^n }{\Delta t} , \psi \right)&
			+  \mathcal{B}({p}^{n+1/2}, \psi) \\
            =  (q^{n+1/2}, \psi) &+ \langle g^{n+1/2}, \psi \rangle_{\Gamma_N},\quad {\forall\psi\in M}.
		\end{aligned}
	\end{equation}

{\textbf{Step 3 (displacement and total-pressure correction).}}
     {Given $p^{n+1}\in M$ and $(\widetilde{\boldsymbol{u}}^{n+1},\widetilde{\xi}^{n+1})\in\boldsymbol{V}\times W$, find $(\boldsymbol{u}^{n+1},\xi^{n+1})\in\boldsymbol{V}\times W$ such that}
	\begin{align}
			\mathcal{A} (\boldsymbol{{u}}^{n+1}-\boldsymbol{\widetilde{u}}^{n+1}, \boldsymbol{v})- \mathcal{D} \left(\boldsymbol{v}, {\xi}^{n+1}-\widetilde{\xi}^{n+1} \right) &= 0,\quad {\forall\boldsymbol v\in\boldsymbol V},\\
			\mathcal{D} \left(\boldsymbol{u}^{n+1}-\boldsymbol{\widetilde{u}}^{n+1}, \phi \right) + \mathcal{S} ({\xi}^{n+1}-\widetilde{\xi}^{n+1}, \phi)  &=  \mathcal{C} \left(  {B} ({p}^{n+1}), \phi \right),\quad {\forall\phi\in W},
	\end{align}
{where $A(p^n)$ and $B(p^{n+1})$ are defined in the same way as before.}

{Algorithm~\ref{al2} states the fully discrete scheme.} {As before, the fully discrete scheme may use any finite element pair $(\boldsymbol{V}_h,W_h)$ whose discrete inf-sup constant is uniform in $h$.}
\begin{algorithm}
\caption{{Mechanics-first predictor--corrector splitting scheme at time step $n+1$.} \label{al2}}
 {\textbf{Step 1: Predict the displacement and total pressure.}}
\noindent {Given $\boldsymbol{u}_h^{n}$, $\xi_h^{n}$, $p_h^{n}$, $p_h^{n-1}$, and $p_h^{n-2}$, solve for $(\widetilde{\boldsymbol{u}}_h^{n+1},\widetilde{\xi}_h^{n+1})$:}
\begin{align}
    \mathbf{A}_m \widetilde{\boldsymbol{u}}_h^{n+1/2}
    - \mathbf{D}_m^T \widetilde{\xi}_h^{n+1/2}
    &= \mathbf{F}_m^{n+1/2}, \label{al2.1}\\
    \mathbf{D}_m(\widetilde{\boldsymbol{u}}_h^{n+1} - \boldsymbol{u}_h^{n})
    + \mathbf{S}_m(\widetilde{\xi}_h^{n+1} - \xi_h^{n})
    &= \mathbf{C}_m A(p_h^{n}).\label{al2.2}
\end{align}

 {\textbf{Step 2: Update the pressure.}}
\noindent {Given $\widetilde{\xi}_h^{n+1}$, $\xi_h^{n}$, and $p_h^{n}$, solve for $p_h^{n+1}$:}
\begin{equation}
    \mathbf{Q}_m(p_h^{n+1} - p_h^{n})
    - \mathbf{C}^T_m(\widetilde{\xi}_h^{n+1} - \xi_h^{n})
    + \Delta t\, \mathbf{B}_m p_h^{n+1/2}
    = \Delta t\, \mathbf{G}_m^{n+1/2}.\label{al2.3}
\end{equation}

 {\textbf{Step 3: Correct the displacement and total pressure.}}
\noindent {Given $p_h^{n+1}$, $\widetilde{\boldsymbol{u}}_h^{n+1}$, and $\widetilde{\xi}_h^{n+1}$, solve for $(\boldsymbol{u}_h^{n+1},\xi_h^{n+1})$:}
\begin{align}
    \mathbf{A}_m(\boldsymbol{u}_h^{n+1} - \widetilde{\boldsymbol{u}}_h^{n+1})
    - \mathbf{D}_m^T(\xi_h^{n+1} - \widetilde{\xi}_h^{n+1})
    &= \boldsymbol{0},\label{al2.4} \\
    \mathbf{D}_m(\boldsymbol{u}_h^{n+1} - \widetilde{\boldsymbol{u}}_h^{n+1})
    + \mathbf{S}_m(\xi_h^{n+1} - \widetilde{\xi}_h^{n+1})
    &= \mathbf{C}_m B(p_h^{n+1}).\label{al2.5}
\end{align}
\end{algorithm}

{We next compare the perturbation-based splitting system with the monolithic Crank--Nicolson scheme.}

{Dividing \eqref{al2.4} by $2$ and adding it to \eqref{al2.1}, and then adding \eqref{al2.2} and \eqref{al2.5}, gives the combined momentum and volumetric-balance equations}
\begin{equation}\label{al2total1}
\begin{aligned}
    \mathbf{A}_m \boldsymbol{u}_h^{n+1/2} 
    - \mathbf{D}_m^T \xi_h^{n+1/2} 
   & = \mathbf{F}_m^{n+1/2},\\
        \mathbf{D}_m(\boldsymbol{u}_h^{n+1} - \boldsymbol{u}_h^{n})
    + \mathbf{S}_m(\xi_h^{n+1} - \xi_h^{n})
    &= \mathbf{C}_m(p_h^{n+1} - p_h^{n})
   .\end{aligned}
   \end{equation}
Denote $\delta\boldsymbol{u} = \boldsymbol{u}_h^{n+1} - \widetilde{\boldsymbol{u}}_h^{n+1}$ 
and $\delta\xi = \xi_h^{n+1} - \widetilde{\xi}_h^{n+1}$. 
 {Step~3 can then be written as}
\begin{equation}\label{eq:step3system}
\begin{pmatrix} \mathbf{A}_m & -\mathbf{D}_m^T \\ \mathbf{D}_m & \mathbf{S}_m \end{pmatrix} 
\begin{pmatrix} \delta\boldsymbol{u} \\ \delta\xi \end{pmatrix} 
= 
\begin{pmatrix} \boldsymbol{0} \\ \mathbf{C}_m B(p_h^{n+1}) \end{pmatrix}.
\end{equation}
{Eliminating $\delta\boldsymbol{u}$ from \eqref{eq:step3system} with the Schur complement gives}
\begin{equation*}
    (\mathbf{D}_m \mathbf{A}_m^{-1}\mathbf{D}_m^T + \mathbf{S}_m)\,\delta\xi 
    = \mathbf{C}_m B(p_h^{n+1}).
\end{equation*}
{Define}
$
    \mathbf{T}_m := \mathbf{S}_m + \mathbf{D}_m \mathbf{A}_m^{-1} \mathbf{D}_m^T,$
{then}
\begin{equation}\label{eq:deltaxi}
    \delta\xi 
    = \xi_h^{n+1} - \widetilde{\xi}_h^{n+1} 
    = \mathbf{T}_m^{-1}\mathbf{C}_m B(p_h^{n+1}).
\end{equation}
{Decomposing $\xi_h^{n+1}-\xi_h^n$ as}
\begin{equation*}
    \xi_h^{n+1} - \xi_h^n 
    = (\xi_h^{n+1} - \widetilde{\xi}_h^{n+1}) + (\widetilde{\xi}_h^{n+1} - \xi_h^n)
    = \delta\xi + (\widetilde{\xi}_h^{n+1} - \xi_h^n),
\end{equation*}
{and substituting this identity into \eqref{al2.3} gives}
\begin{equation*}
    \mathbf{Q}_m(p_h^{n+1} - p_h^{n}) 
    - \mathbf{C}_m^T({\xi}_h^{n+1} - \xi_h^{n})
    + \mathbf{C}_m^T\,\delta\xi
    + \Delta t\,\mathbf{B}_m p_h^{n+1/2} 
    = \Delta t\,\mathbf{G}_m^{n+1/2}.
\end{equation*}
{Using \eqref{eq:deltaxi}, we obtain}
\begin{equation}\label{eq:step2equiv}
    \mathbf{Q}_m(p_h^{n+1} - p_h^{n}) 
    - \mathbf{C}_m^T({\xi}_h^{n+1} - \xi_h^{n})
    +\underbrace{\mathbf{C}_m^T\mathbf{T}_m^{-1}\mathbf{C}_m 
    B(p_h^{n+1})}_{\text{stabilization } \mathcal{O}(\Delta t^3)}
    + \Delta t\,\mathbf{B}_m p_h^{n+1/2} 
    = \Delta t\,\mathbf{G}_m^{n+1/2}.
\end{equation}
{Therefore, Algorithm~\ref{al2} is algebraically equivalent to the stabilized coupled formulation \eqref{al2total1}, \eqref{eq:step2equiv}. For a sufficiently smooth exact pressure, its added term is formally $\mathcal{O}(\Delta t^3)$. The following analysis supplies the missing uniform control of $\mathbf T_m^{-1}$ and of the resulting multistep pressure recurrence.}

\begingroup
\subsubsection{Temporal error estimate for the mechanics-first scheme}

Set
\begin{equation}\label{mf-schur-operators}
    \mathbf L_m:=\mathbf C_m^T\mathbf T_m^{-1}\mathbf C_m,
    \qquad
    \mathbf M_m:=\mathbf Q_m-\mathbf L_m,
    \qquad
    \rho_h:=\lambda_{\max}
    \left(\mathbf Q_m^{-1/2}\mathbf L_m\mathbf Q_m^{-1/2}\right).
\end{equation}
The matrix $\mathbf L_m$ is symmetric positive semidefinite.  More
importantly, its size can be bounded independently of the mesh.  Indeed, the
discrete inf--sup condition and
$\beta_h=\widetilde\beta_h/\sqrt{2\mu}$ give
\begin{equation}\label{mf-schur-bound}
    0\preceq \mathbf L_m\preceq \rho_h\mathbf Q_m,
    \qquad
    \rho_h\leq \frac{1}{1+\lambda\beta_h^2}
    \leq \frac{1}{1+\lambda\widetilde\beta_h^2/(2\mu)}<1.
\end{equation}
To see this, for $r_h\in M_h$ let $\eta_h\in W_h$ be the total-pressure component of the mechanics solution driven by $r_h$.  The associated Schur
complement is
$\mathbf T_m=\mathbf S_m+\mathbf D_m\mathbf A_m^{-1}\mathbf D_m^T$, and hence
\[
 \langle\mathbf T_m\eta_h,\eta_h\rangle
 \geq (\lambda^{-1}+\beta_h^2)\|\eta_h\|_0^2.
\]
The Cauchy--Schwarz inequality for the $L^2$ coupling then yields
\[
 r_h^T\mathbf L_m r_h
 \leq \frac{\alpha^2}{\lambda(1+\lambda\beta_h^2)}\|r_h\|_0^2
 \leq \frac{1}{1+\lambda\beta_h^2}\,r_h^T\mathbf Q_m r_h,
\]
which proves \eqref{mf-schur-bound}.  For any symmetric positive-definite discrete operator $\mathbf H$, we set $\|v\|_{\mathbf H}:=\langle\mathbf H v,v\rangle^{1/2}
$. We next record the multistep stability
fact used below.

\begin{lemma}[A $G$-stability inequality]\label{lem-mf-gstab}
Let $\mathbf Q$ be symmetric positive definite and let $\mathbf L$ be
symmetric positive semidefinite with
$0\preceq\mathbf L\preceq\rho\mathbf Q$ for some $\rho<4/13$.
For
$\boldsymbol v^{\,n+1}:=(v^{n+1},v^n,v^{n-1})^T$, there is a symmetric
positive-definite block operator $\mathbf G=\mathbf G(\mathbf Q,\mathbf L)$
such that
\begin{align}\label{mf-gstab-ineq}
 &\left\langle
 (\mathbf Q-\mathbf L)Dv^{n+1}+\mathbf L B(v^{n+1}),v^{n+1}
 \right\rangle \notag\\
 &\hspace{2cm}\geq
 \frac12\left(
 \|\boldsymbol v^{\,n+1}\|_{\mathbf G}^2
 -\|\boldsymbol v^{\,n}\|_{\mathbf G}^2\right).
\end{align}
Moreover, with constants depending only on $\rho$,
\begin{equation}\label{mf-g-equivalence}
 c_\rho\sum_{j=0}^2\|v^{n+1-j}\|_{\mathbf Q}^2
 \leq \|\boldsymbol v^{\,n+1}\|_{\mathbf G}^2
 \leq C_\rho\sum_{j=0}^2\|v^{n+1-j}\|_{\mathbf Q}^2.
\end{equation}
\end{lemma}

\begin{proof}
After the change of variables $w=\mathbf Q^{1/2}v$, diagonalize the
self-adjoint operator
$\mathbf Q^{-1/2}\mathbf L\mathbf Q^{-1/2}$.  For an eigenvalue
$\theta\in[0,\rho]$, the difference expression on the left of
\eqref{mf-gstab-ineq} has characteristic polynomial
\[
 \chi_\theta(\zeta)
 =\zeta^3-(1+2\theta)\zeta^2+3\theta\zeta-\theta.
\]
Writing $c=\cos\varphi$ gives
\begin{align*}
 \operatorname{Re}\!\left(
 \chi_\theta(e^{\mathrm i\varphi})e^{-3\mathrm i\varphi}\right)
 &=(1-c)\left(1-3\theta-2\theta c+4\theta c^2\right)\\
 &\geq (1-c)\left(1-\frac{13}{4}\rho\right)\geq0,
\end{align*}
because the quadratic in the first line attains its minimum at $c=1/4$.
Dahlquist's positive-real algebraic lemma \cite{Dahlquist1978} therefore
provides a positive-definite $G$-matrix and a nonnegative remainder for each
$\theta$.  The strict margin $\rho<4/13$, followed by the spectral theorem,
gives the uniform inequality \eqref{mf-gstab-ineq} and the norm equivalence
\eqref{mf-g-equivalence}.
\end{proof}

Let $(\boldsymbol u_h(t),\xi_h(t),p_h(t))$ denote the solution of the
continuous-in-time Galerkin system on
$\boldsymbol V_h\times W_h\times M_h$, and let
$(\boldsymbol u_h^n,\xi_h^n,p_h^n)$ be produced by Algorithm~\ref{al2}.
Define
\[
 e_{\boldsymbol u,h}^n=\boldsymbol u_h(t_n)-\boldsymbol u_h^n,
 \qquad e_{\xi,h}^n=\xi_h(t_n)-\xi_h^n,
 \qquad e_{p,h}^n=p_h(t_n)-p_h^n,
\]
and
\begin{align}\label{mf-error-energy}
 \mathcal E_{h}^n:={}&
 \|e_{\boldsymbol u,h}^n\|_{\mathcal A}^2
 +\|\alpha e_{p,h}^n-e_{\xi,h}^n\|_{\mathcal S}^2
 +\|e_{p,h}^n\|_{c_0}^2,\\
 \mathcal E_{\mathrm{st}}^{\mathrm{mf}}:={}&
 \sum_{j=0}^2\mathcal E_h^j
 +\Delta t\|e_{p,h}^2\|_{\mathcal B}^2.\notag
\end{align}

\begin{theorem}[Temporal error of Algorithm~\ref{al2}]\label{thm-mf-error}
Assume that the startup values satisfy the two discrete mechanics constraints
and that
$\mathcal E_{\mathrm{st}}^{\mathrm{mf}}
\leq C(\Delta t)^4\mathcal R_{\mathrm{mf},h}$; exact starting values are
included as a special case.  Suppose
that
\begin{equation}\label{mf-coupling-condition}
 \rho_h<\frac4{13}.
\end{equation}
A mesh-independent sufficient condition for \eqref{mf-coupling-condition} is
\begin{equation}\label{mf-lambda-condition}
 \lambda>\frac{9\mu}{2\widetilde\beta_h^2}.
\end{equation}
If $p_h,\xi_h\in W^{3,2}(0,T;L^2(\Omega))$, then, for every
$N\geq2$ and every $\Delta t>0$ with $t_{N+1}\leq T$,
\begin{align}\label{mf-main-error}
 &\max_{2\leq j\leq N+1}\mathcal E_h^j
 +\Delta t\|e_{p,h}^{N+1}\|_{\mathcal B}^2
 +\Delta t\sum_{n=2}^N
 \|e_{p,h}^{n+1/2}\|_{\mathcal B}^2 \notag\\
 &\qquad\leq C_\rho\left(
 \mathcal E_{\mathrm{st}}^{\mathrm{mf}}
 +(\Delta t)^4\mathcal R_{\mathrm{mf},h}\right),
\end{align}
where
\begin{equation}\label{mf-regularity}
 \mathcal R_{\mathrm{mf},h}:=
 \int_0^T\left[
 \left(c_0+\frac{\alpha^2}{\lambda}\right)
 \|\partial_{ttt}p_h\|_0^2
 +\frac1\lambda\|\partial_{ttt}\xi_h\|_0^2
 \right]dt.
\end{equation}
The constant $C_\rho$ is independent of $h$ and $\Delta t$ when
$\rho_h\leq\rho<4/13$.  Consequently, compatible second-order startup gives
second-order temporal convergence of Algorithm~\ref{al2}.  In particular,
the estimate imposes no time-step restriction.
\end{theorem}

\begin{proof}
The monolithic startup satisfies the nodal mechanics equations.  Equations
\eqref{al2total1} and induction therefore show that, at every subsequent
time level,
\begin{align}\label{mf-nodal-error-system}
 \mathbf A_m e_{\boldsymbol u,h}^n-\mathbf D_m^T e_{\xi,h}^n&=0,\notag\\
 \mathbf D_m e_{\boldsymbol u,h}^n+\mathbf S_m e_{\xi,h}^n
 &=\mathbf C_m e_{p,h}^n.
\end{align}
Eliminating the mechanics errors gives
$e_{\xi,h}^n=\mathbf T_m^{-1}\mathbf C_m e_{p,h}^n$.
Testing the two equations in \eqref{mf-nodal-error-system} by the mechanics
errors and expanding the definition of $\mathcal E_h^n$ yield the exact
identity
\begin{equation}\label{mf-energy-schur-identity}
 \mathcal E_h^n
 =(e_{p,h}^n)^T(\mathbf Q_m-\mathbf L_m)e_{p,h}^n
 =(e_{p,h}^n)^T\mathbf M_m e_{p,h}^n.
\end{equation}

For a sufficiently smooth function $v$, set
\[
 \tau_v^{n+1}:=\frac{\Delta t}{2}
 \bigl(\partial_tv(t_{n+1})+\partial_tv(t_n)\bigr)
 -\bigl(v(t_{n+1})-v(t_n)\bigr).
\]
Subtracting \eqref{eq:step2equiv} from the endpoint-averaged semidiscrete
flow equation and using \eqref{mf-nodal-error-system} gives the pressure-only
error recurrence
\begin{equation}\label{mf-pressure-error-recurrence}
 \mathbf M_mDe_{p,h}^{n+1}
 +\mathbf L_mB(e_{p,h}^{n+1})
 +\Delta t\,\mathbf B_m e_{p,h}^{n+1/2}
 =R_h^{n+1},
\end{equation}
where
\begin{equation}\label{mf-residual}
 R_h^{n+1}=\mathbf L_mB(p_h(t_{n+1}))
 -\mathbf Q_m\tau_p^{n+1}+\mathbf C_m^T\tau_\xi^{n+1}.
\end{equation}
Lemma~\ref{lem1}, three applications of the fundamental theorem of calculus
to $B(p_h(t_{n+1}))$, and \eqref{mf-schur-bound} imply
\begin{equation}\label{mf-residual-bound}
 \sum_{n=2}^N\|R_h^{n+1}\|_{\mathbf Q_m^{-1}}^2
 \leq C_\rho(\Delta t)^5\mathcal R_{\mathrm{mf},h}.
\end{equation}
Here we also used
\[
 \|\mathbf L_m v\|_{\mathbf Q_m^{-1}}
 \leq\rho_h\|v\|_{\mathbf Q_m},
 \qquad
 \|\mathbf C_m^T\eta\|_{\mathbf Q_m^{-1}}
 \leq\lambda^{-1/2}\|\eta\|_0.
\]
The overlapping intervals $[t_{n-2},t_{n+1}]$ in the third-difference
estimate have uniformly bounded multiplicity.

Test \eqref{mf-pressure-error-recurrence} by $e_{p,h}^{n+1}$ and use
Lemma~\ref{lem-mf-gstab}.  The diffusion term satisfies
\begin{align*}
 \Delta t\,\mathcal B(e_{p,h}^{n+1/2},e_{p,h}^{n+1})
 ={}&\frac{\Delta t}{4}\left(
 \|e_{p,h}^{n+1}\|_{\mathcal B}^2
 -\|e_{p,h}^{n}\|_{\mathcal B}^2\right)
 +\Delta t\|e_{p,h}^{n+1/2}\|_{\mathcal B}^2.
\end{align*}
After summing from $n=2$ to an arbitrary terminal index, the left-hand side
therefore telescopes into a positive $G$-energy, the final diffusion energy,
and the accumulated midpoint dissipation.  Let $k$ be an index at which the
$G$-energy is maximal.  By \eqref{mf-g-equivalence},
\begin{align*}
 \sum_{n=2}^{k-1}\langle R_h^{n+1},e_{p,h}^{n+1}\rangle
 &\leq C_\rho
 \max_{2\leq j\leq k}\|\boldsymbol e_{p,h}^{\,j}\|_{\mathbf G}
 \sum_{n=2}^{k-1}\|R_h^{n+1}\|_{\mathbf Q_m^{-1}}.
\end{align*}
Young's inequality, followed by
$(\sum_n a_n)^2\leq N\sum_n a_n^2$ and
$N\Delta t\leq T$, gives
\begin{align*}
 \max_{2\leq j\leq N+1}
 \|\boldsymbol e_{p,h}^{\,j}\|_{\mathbf G}^2
 &\leq C_\rho\left(
 \mathcal E_{\mathrm{st}}^{\mathrm{mf}}
 +(\Delta t)^{-1}\sum_{n=2}^N
 \|R_h^{n+1}\|_{\mathbf Q_m^{-1}}^2\right)\\
 &\leq C_\rho\left(
 \mathcal E_{\mathrm{st}}^{\mathrm{mf}}
 +(\Delta t)^4\mathcal R_{\mathrm{mf},h}\right).
\end{align*}
Finally, \eqref{mf-schur-bound}, \eqref{mf-g-equivalence}, and
\eqref{mf-energy-schur-identity} convert the $G$-energy back to the physical
error energy and prove \eqref{mf-main-error}.  Condition
\eqref{mf-lambda-condition} follows directly from
\eqref{mf-schur-bound}, since it makes
$[1+\lambda\widetilde\beta_h^2/(2\mu)]^{-1}<4/13$.
\end{proof}
\endgroup

{For clarity about computational work, Algorithm~\ref{al1} requires two pressure-type solves and one Stokes-type solve per time step, whereas Algorithm~\ref{al2} requires one pressure-type solve and two Stokes-type solves. For fixed $\Delta t$ and fixed coefficients, the corresponding matrices are time independent and their factorizations or preconditioners can be reused. Nevertheless, the present experiments use direct solvers and contain no timing, iteration, or memory comparison; we therefore make no claim that either splitting method is cheaper than a monolithic Crank--Nicolson or fixed-stress implementation.}
	\section{Numerical experiments}\label{experience}
{We evaluate the proposed algorithms through convergence studies and two three-dimensional benchmarks. The convergence study supports the proved second-order rates for both algorithms; the benchmarks model brain poroelasticity and footing-induced consolidation. }
		\subsection{\texorpdfstring{{Temporal and Spatial Convergence Tests}}{Temporal and Spatial Convergence Tests}}
	 {Let $\Omega=[0,1]^2$. We choose the body force $\boldsymbol{f}$ and source term $q$ in \eqref{govern1} so that the exact solution is}
	\begin{equation*}
		\begin{aligned}
			&	\boldsymbol{u}(x,y,t)= \left(
			\begin{array}{lr}
				e^{-t}\left({\sin}\left(2\pi y\right) \left(-1+{\cos}(2\pi x)\right)+\dfrac{1}{\mu+\lambda}{\sin}(\pi x){\sin}(\pi y)\right)  \\
				e^{-t}\left({\sin}\left(2\pi x\right) \left(1-{\cos}(2\pi y)\right)+\dfrac{1}{\mu+\lambda}{\sin}(\pi x){\sin}(\pi y)\right)  
			\end{array}
			\right), \\
			&	p(x,y,t)=e^{-t}{\sin}(\pi x) {\sin}(\pi y).
		\end{aligned}
	\end{equation*}
   {To assess parameter robustness, we consider the configurations in Table~\ref{tab:cases}, including cases with small $c_0$ and $\kappa$.}
\begin{table}[h!]
\centering
\caption{{Parameter sets with $\nu\in[0.3,0.49]$ and decreasing values of $c_0$ and $\kappa$.}}
\label{tab:cases}
\begin{tabular}{ccccccccc}
\hline
Case & $E$ & $\nu$ & $\lambda$ & $\mu$ & $c_0$ & $\kappa$ & $\alpha$ 
& $\frac{\alpha^2}{c_0(\lambda+\mu)}$ \\
\hline
1 & $1$ & $0.3$   & $0.577$ & $0.385$ & $10^{-1}$ & $10^{-1}$ & $1$ 
& $10.4$ \\
2 & $1$ & $0.45$  & $3.103$ & $0.345$ & $10^{-3}$ & $10^{-3}$ & $1$ 
& $290$ \\
3 & $1$ & $0.49$ & $16.44$ & $0.336$ & $10^{-6}$ & $10^{-6}$ & $1$ 
& $5960$ \\
\hline
\end{tabular}
\end{table}

\begin{figure}[htbp]  
    \centering
    \includegraphics[width=13cm, height=4.2cm]{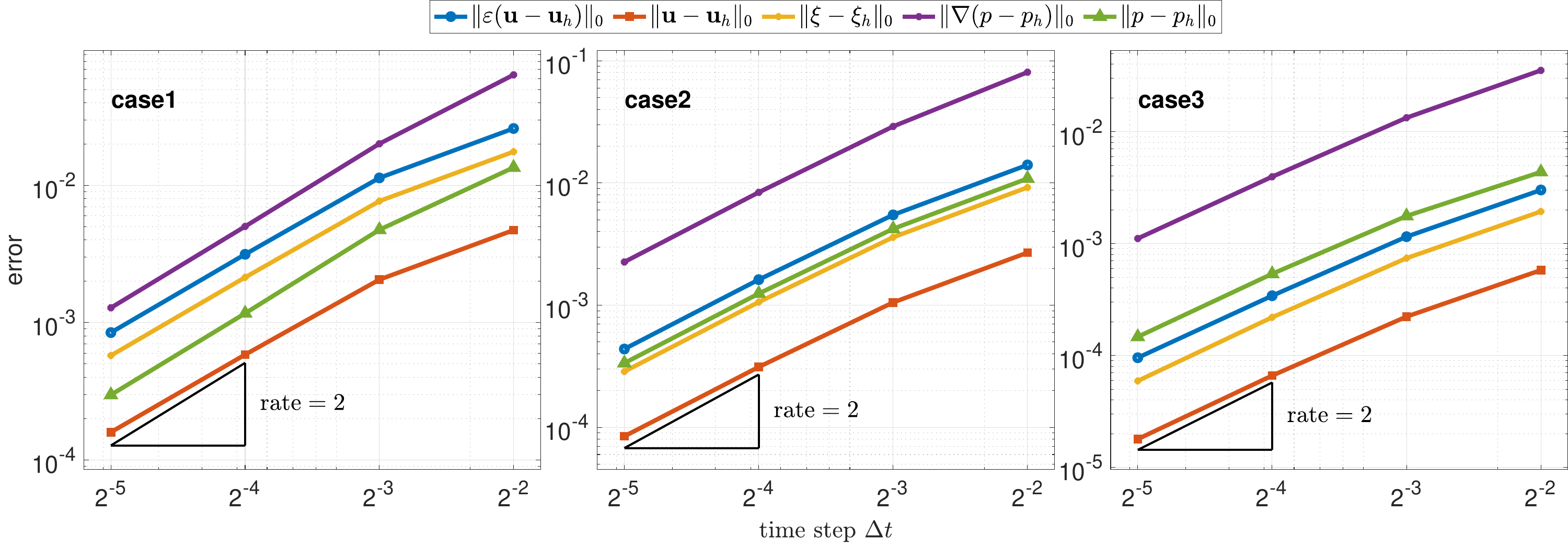}
    \caption{{Temporal convergence results for Algorithm~\ref{al1}.}}
    \label{fig:al1}
\end{figure}

\begin{figure}[htbp]  
    \centering
    \vspace{-0.5cm}
    \includegraphics[width=13cm, height=4.2cm]{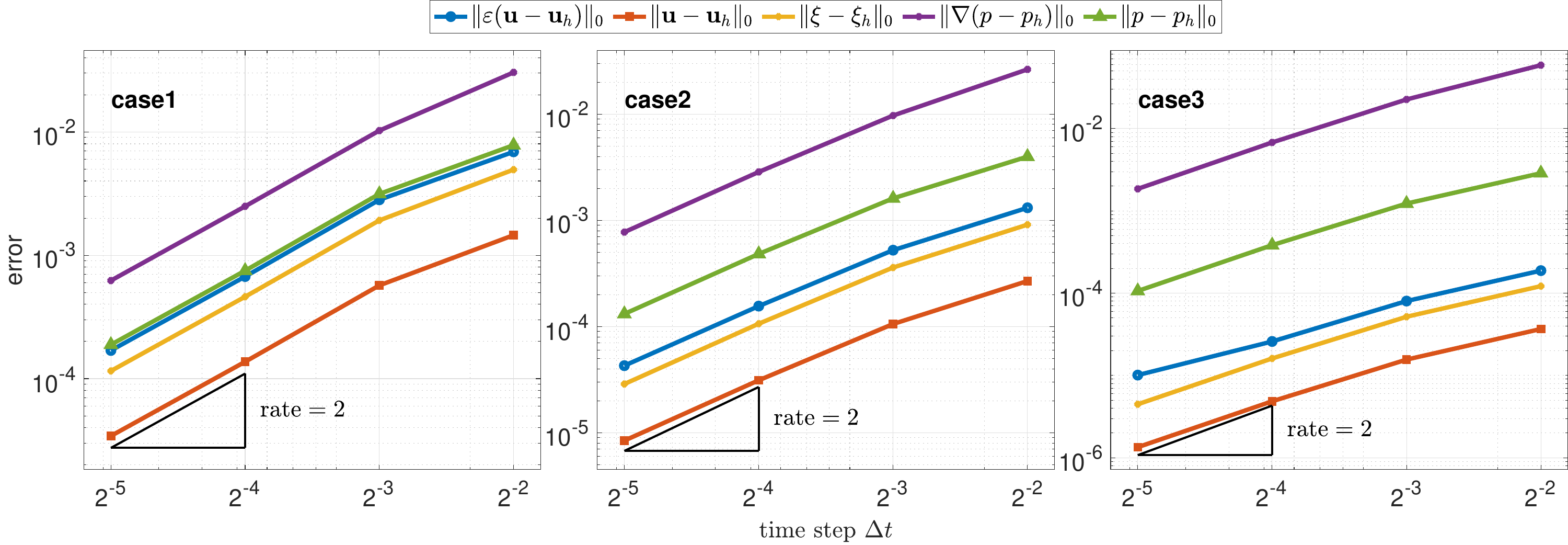}
    \caption{{Temporal convergence results for Algorithm~\ref{al2}.}}
    \label{fig:al2}
\end{figure}

{For all three cases in Table~\ref{tab:cases}, we use Taylor--Hood $(\boldsymbol{P}_3,P_2)$ elements for $(\boldsymbol{u}_h,\xi_h)$ and $P_2$ elements for $p_h$. Here $N=100$ denotes 100 uniform subdivisions in each coordinate direction. The spatial mesh is therefore sufficiently fine that the spatial error is negligible relative to the temporal error. The two monolithic Crank--Nicolson startup steps described in Section~\ref{sch} are used in every convergence test. We then vary $\Delta t$ to assess temporal convergence.} Figures \ref{fig:al1} and \ref{fig:al2} demonstrate the optimal second-order temporal convergence of both algorithms, even in the strong-coupling condition characterized by a relatively large value of $\frac{\alpha^2}{c_0(\lambda+\mu)}$, as defined in \cite{semi-explicit_2021,semi-explicit_2023}.

\begin{figure}[htbp]  
    \centering
    \includegraphics[width=8.5cm, height=6cm]{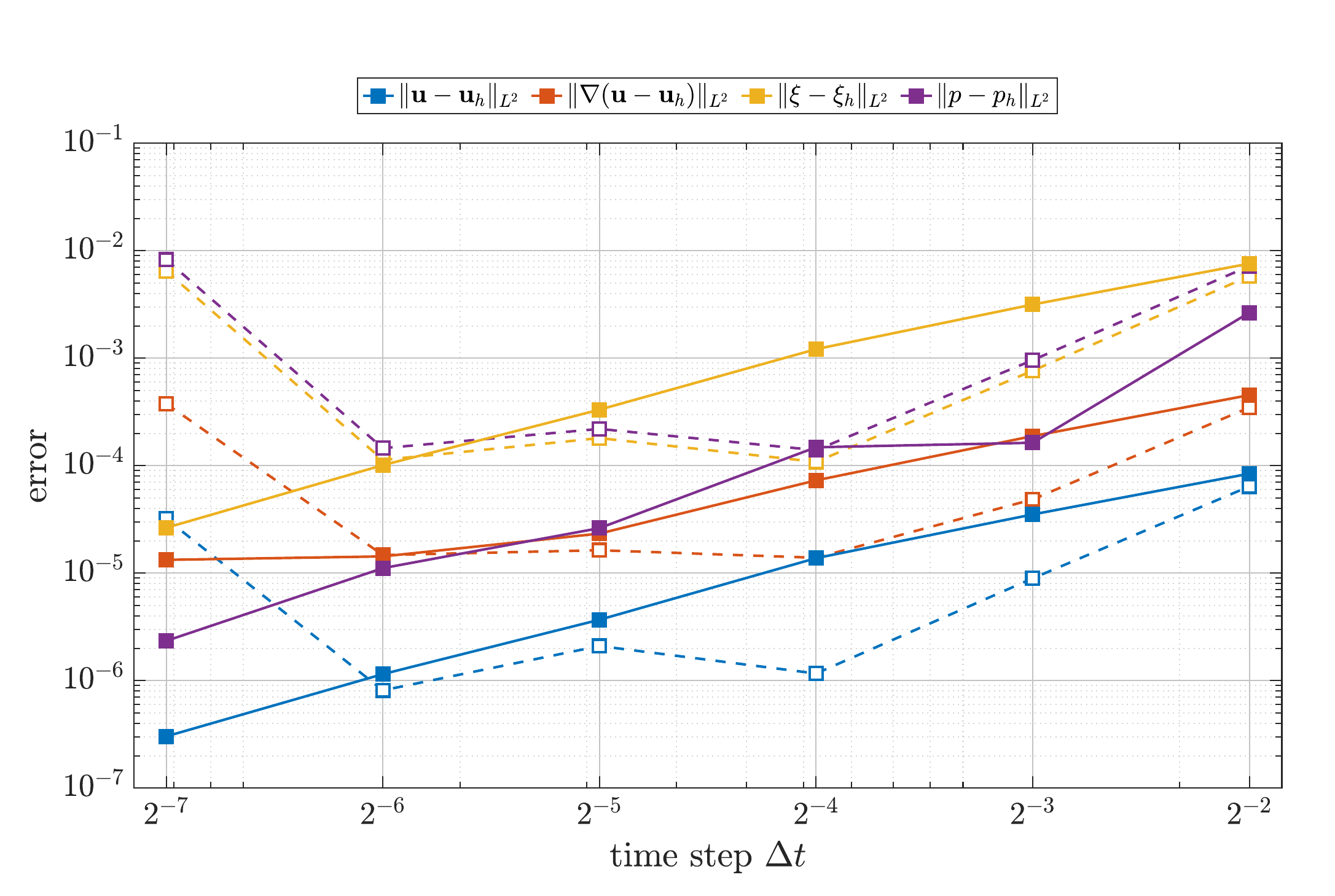}
\caption{{
Temporal errors for the two-step and three-step methods with
$\alpha=1$, $c_{0}=10^{-6}$, $\kappa=10^{-1}$,
$\lambda=5$, $\mu=10$, where 
$\alpha^{2}/[c_{0}(\lambda+\mu)]
=6.667\times10^{4}$.
Dashed lines with open squares denote the two-step method,
whereas solid lines with filled squares denote the three-step method.
}}
    \label{fig:comex}
\end{figure}

Figure~\ref{fig:comex} compares the temporal errors of the two-step method (without correction) and the proposed three-step method in a strongly coupled condition. As the time step decreases, the errors of the two-step method stagnate and eventually grow substantially. By contrast, the three-step method maintains stable convergence.
\begin{table}[htbp]
\centering
\small
\caption{Spatial error results for
$E=1.0$, $\nu=0.4999999$, $\alpha=1.0$, $c_0=10^{-6}$, and
$\kappa=10^{-4}$.}
\label{commytable}
\setlength{\tabcolsep}{2pt}
\begin{tabular}{cccccccccc}
\hline
$h$ & $\Delta t$
& $\|\nabla(\boldsymbol{u}-\boldsymbol{u}_h)\|_{0}$ & rate
& $\|p-p_h\|_{0}$ & rate
& $\|\nabla(p-p_h)\|_{0}$ & rate
& $\|\xi-\xi_h\|_{0}$ & rate
\\
\hline
$1/4$ & $1/4$
& 1.286e-01 &
& 1.548e-03 &
& 5.319e-02 &
& 1.418e-02 &
\\
$1/8$ & $1/16$
& 2.314e-02 & 2.47
& 2.148e-04 & 2.85
& 1.386e-02 & 1.94
& 2.321e-03 & 2.61
\\
$1/16$ & $1/64$
& 3.182e-03 & 2.86
& 2.892e-05 & 2.89
& 3.331e-03 & 2.06
& 2.447e-04 & 3.25
\\
$1/32$ & $1/256$
& 4.074e-04 & 2.97
& 3.453e-06 & 3.07
& 8.121e-04 & 2.04
& 2.480e-05 & 3.30
\\
$1/64$ & $1/1024$
& 5.123e-05 & 2.99
& 4.268e-07 & 3.02
& 2.056e-04 & 1.98
& 2.645e-06 & 3.23
\\
\hline
\end{tabular}
\end{table}
{The results in Table~\ref{commytable} show the expected spatial convergence rates of the $(\boldsymbol{P}_3,P_2)$--$P_2$ discretization in the nearly incompressible limit.} 

\subsection{\texorpdfstring{{Single-Pressure Poroelasticity in the Human Brain}}{Single-Pressure Poroelasticity in the Human Brain}}
{To evaluate the decoupling strategies in a biomechanical setting, we consider the single-pressure poroelastic benchmark from \cite{lee_mixed_2019}. Algorithms~\ref{al1} and \ref{al2} provide the time discretizations, while the monolithic Crank--Nicolson scheme supplies the starting values required by the multistep procedure.}
{The computation uses a coarsened finite element mesh of the Colin 27 Adult Brain Atlas containing $99{,}605$ cells and $29{,}037$ vertices. The boundary $\partial\Omega$ consists of the outer skull boundary $\partial\Omega_s$ and the inner ventricular boundary $\partial\Omega_v$. To examine local pressure variations, we monitor three representative points:}
\[
x_0=(89.9,108.9,82.3),\quad
x_1=(102.2,139.3,82.3),\quad
x_2=(110.7,108.9,98.5).
\]
{These points lie near the center of the mesh, on the central $z$-plane, and on the central $y$-plane, respectively.}

{We set ${f}_1 = \frac12 \bigl(1 - \cos(2\pi t)\bigr), f_2 \equiv f_3 \equiv 0$, $q\equiv0$ and take all initial data to be zero. The boundary conditions are}
\begin{align*}
    \boldsymbol{u}=0 \quad \text{on } \partial\Omega_s, \quad
    (\boldsymbol{\sigma}(\boldsymbol{u})-\alpha p {\boldsymbol{I}})\boldsymbol{n} =10\boldsymbol{n} \quad \text{on } \partial\Omega_v, \quad
    p=10 \quad \text{on } \partial\Omega .
\end{align*}
{where $\boldsymbol{n}$ is the outward unit normal. The model parameters are}
\begin{align*}
    &\lambda = 9.08 \times 10^3, \quad \kappa = 1.43 \times 10^{-7}, \quad \mu = 5.48 \times 10^2,\\
    &c_0 = 2.90 \times 10^{-4}, \quad \alpha = 0.4.
\end{align*}

\begin{figure}[!htbp]
	\centering
	\captionsetup[subfigure]{labelformat=simple}
	\renewcommand\thesubfigure{(\alph{subfigure})}
	
	\begin{subfigure}[t]{0.4\textwidth}
		\centering
		\includegraphics[width=\linewidth]{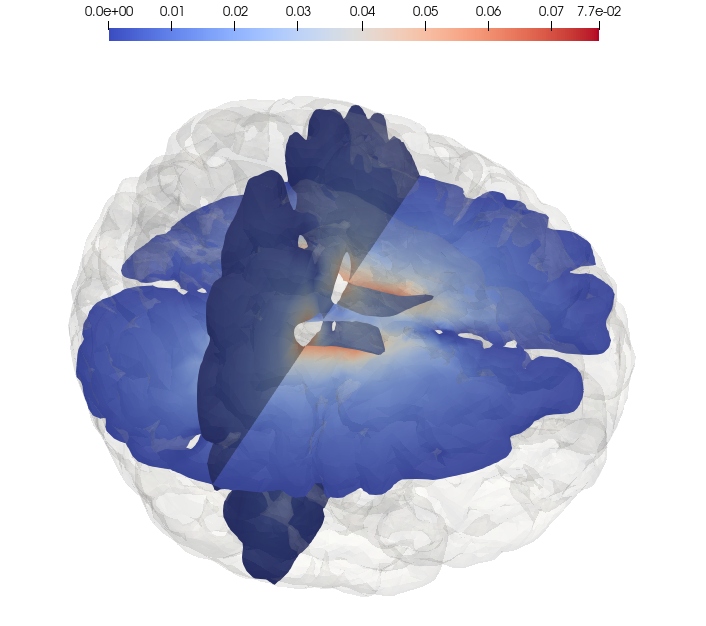}
		\caption{{Displacement magnitude $\lvert\mathbf{u}\rvert$ from Algorithm~\ref{al1}.}}
		\label{fig3a}
	\end{subfigure}
	\hfill
	\begin{subfigure}[t]{0.4\textwidth}
		\centering
		\includegraphics[width=\linewidth]{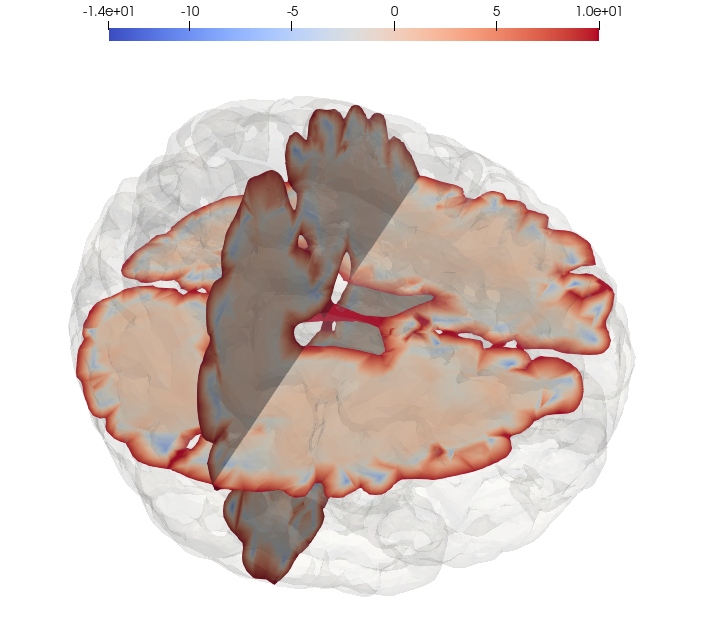}
		\caption{{Pressure $p$ from Algorithm~\ref{al1}.}}
		\label{fig3b}
	\end{subfigure}
    \hfill
    \begin{subfigure}[t]{0.4\textwidth}
        \centering
        \includegraphics[width=\linewidth]{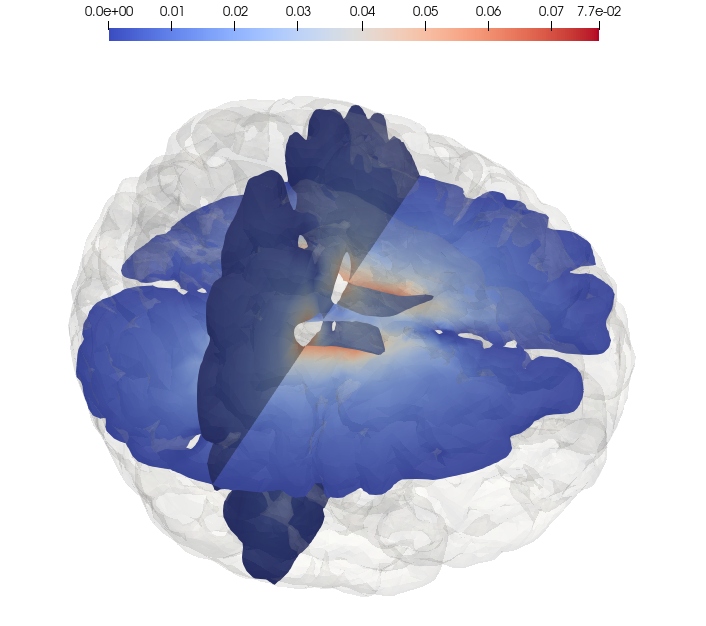}
        \caption{{Displacement magnitude $\lvert\mathbf{u}\rvert$ from Algorithm~\ref{al2}.}}
        \label{fig3c}
	\end{subfigure}
	\hfill
	\begin{subfigure}[t]{0.4\textwidth}
		\centering
		\includegraphics[width=\linewidth]{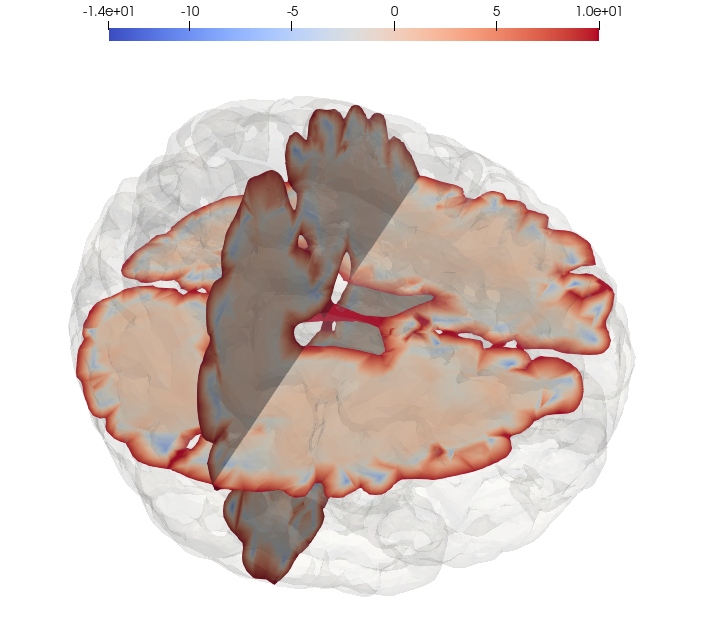}
		\caption{{Pressure $p$ from Algorithm~\ref{al2}.}}
		\label{fig3d}
	\end{subfigure}
	
	\renewcommand{\figurename}{\textbf{Fig}.}
	\caption{\footnotesize{Computed displacement and pressure fields in the brain model.}}
	\label{fig3}
\end{figure}

\begin{figure}[!htbp]
	\centering
	\captionsetup[subfigure]{labelformat=simple}
	\renewcommand\thesubfigure{(\alph{subfigure})}
	
	\begin{subfigure}[t]{0.48\textwidth}
		\centering
		\includegraphics[width=\linewidth]{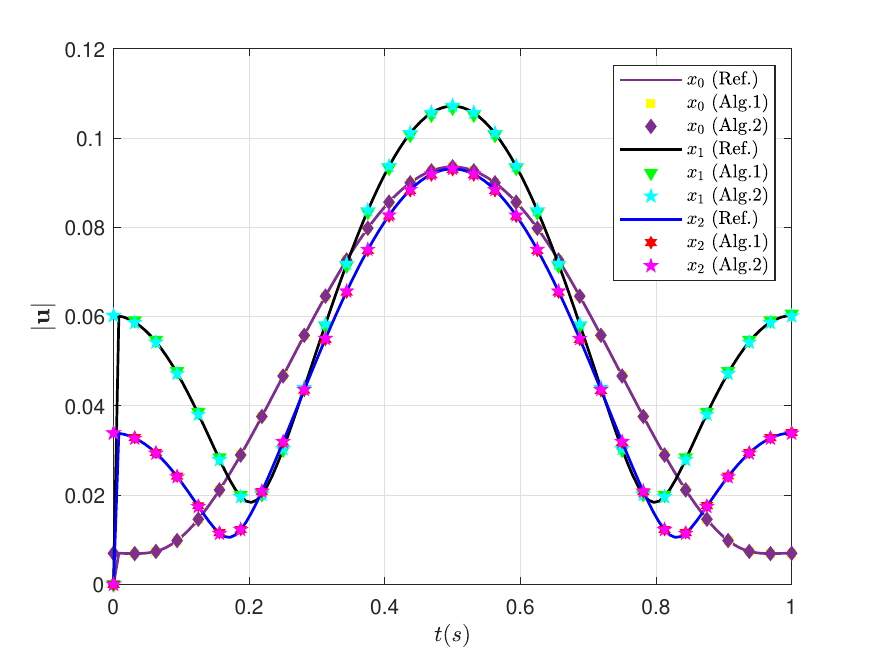}
		\caption{Displacement magnitude $\vert \mathbf{u} \vert$.}
		\label{fig4a}
	\end{subfigure}
	\hfill
	\begin{subfigure}[t]{0.48\textwidth}
		\centering
		\includegraphics[width=\linewidth]{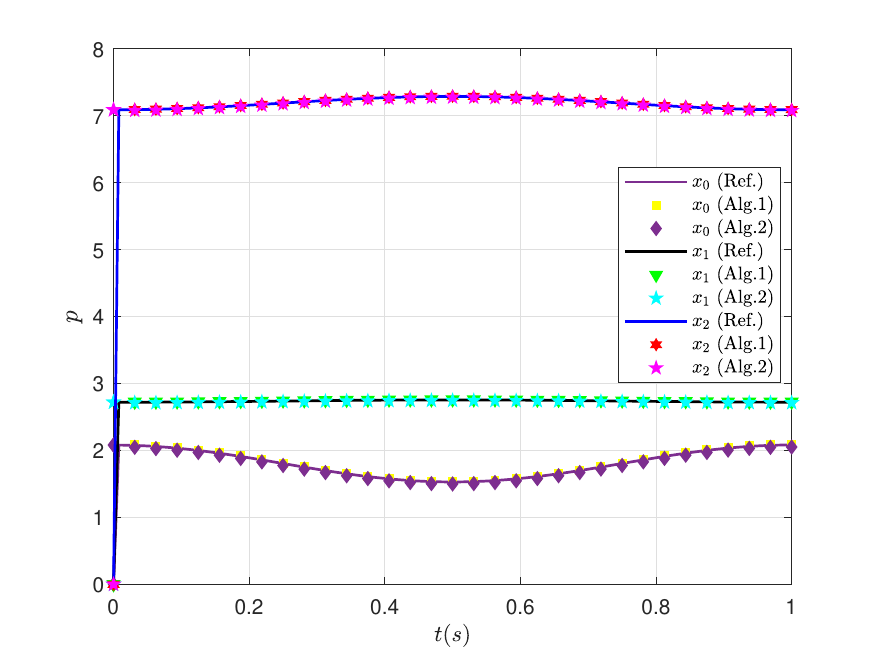}
		\caption{Pressure $p$.}
		\label{fig4b}
	\end{subfigure}
	\renewcommand{\figurename}{\textbf{Fig}.}
	\caption{{Comparison of the splitting solutions with the reference solution at the observation points.}}
	\label{fig4}
\end{figure}

{We solve the resulting linear systems over the time interval $[0,1]$ using $32$ uniform time steps. Figure~\ref{fig3} shows the fields at the final time. A monolithic Crank--Nicolson solution with $\Delta t=2^{-9}$ serves as the reference. Figure~\ref{fig4} compares the corresponding displacement and pressure histories at the observation points. Both splitting schemes agree closely with the reference solution, demonstrating their effectiveness for this biomechanical problem.}

\subsection{\texorpdfstring{{Three-Dimensional Footing Problem}}{Three-Dimensional Footing Problem}}
{Our final example is the footing benchmark from \cite{Storvik2019} on the unit cube $\Omega=[0,1]^3$. We apply the time-dependent compressive traction}
\[
\hat{\boldsymbol{\sigma}}\boldsymbol{n}(t)=(0,0,-t\,10^{10})^T
\]
{to the central region of the top surface,}
\[
\Gamma_N=[0.25,0.75]\times[0.25,0.75]\times\{1\}.
\]
{The bottom boundary is clamped, and the remaining mechanical boundaries are traction-free. For the flow problem, we impose a no-flow condition on $\Gamma_N$ and zero pressure on the rest of the boundary. The isotropic material parameters are}
\begin{align*}
    &\lambda = 2.7778 \times 10^{10}, \quad  \kappa = 1.0 \times 10^{-13},  \quad \mu = 4.1667 \times 10^{10}, \quad c_0 = 1.0 \times 10^{-11}, \quad \alpha = 1.0.
\end{align*}

\begin{figure}[!htbp]
	\centering
	\captionsetup[subfigure]{labelformat=simple}
	\renewcommand\thesubfigure{(\alph{subfigure})}
	
	\begin{subfigure}[t]{0.46\textwidth}
		\centering
		\includegraphics[width=\linewidth]{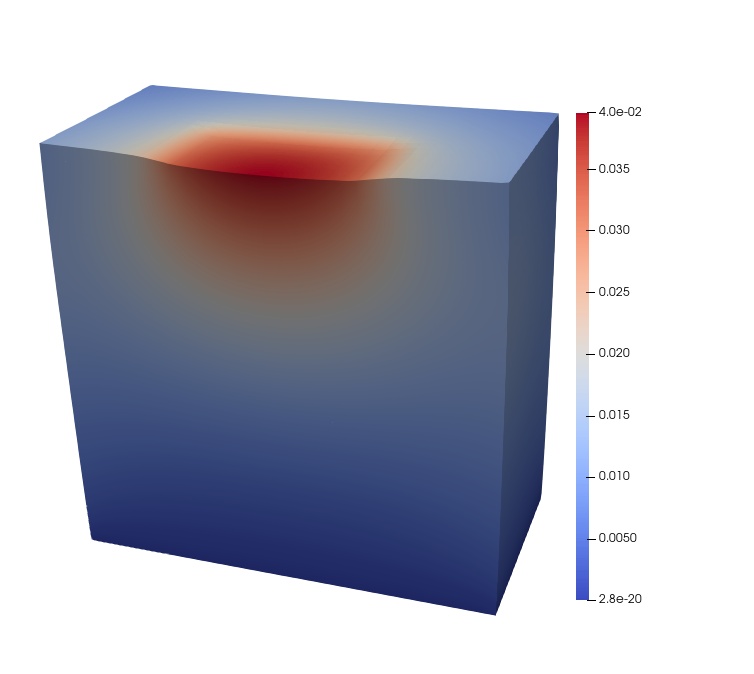}
		\caption{{Displacement magnitude $\lvert\mathbf{u}\rvert$ from Algorithm~\ref{al1}.}}
		\label{fig5a}
	\end{subfigure}
	\hfill
	\begin{subfigure}[t]{0.46\textwidth}
		\centering
		\includegraphics[width=\linewidth]{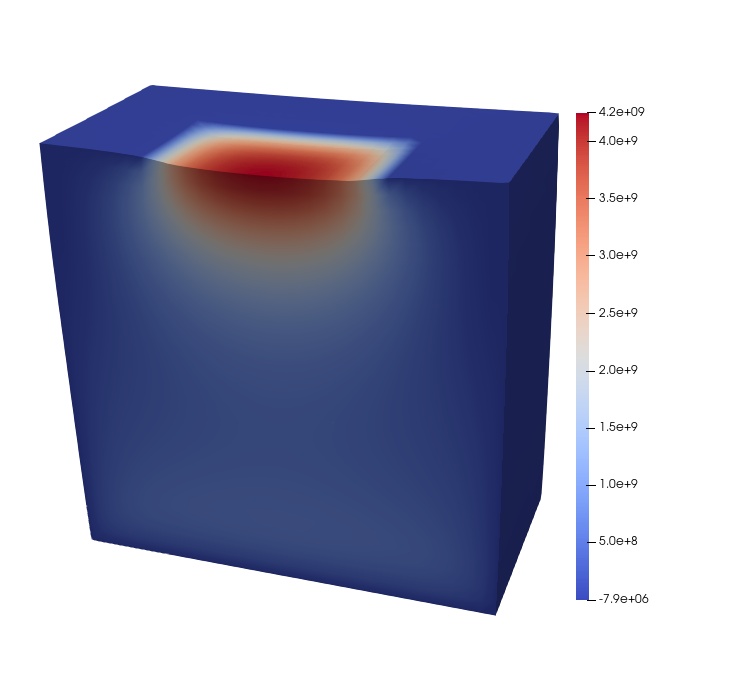}
		\caption{{Pressure $p$ from Algorithm~\ref{al1}.}}
		\label{fig5b}
	\end{subfigure}
    \hfill
    \begin{subfigure}[t]{0.48\textwidth}
		\centering
		\includegraphics[width=\linewidth]{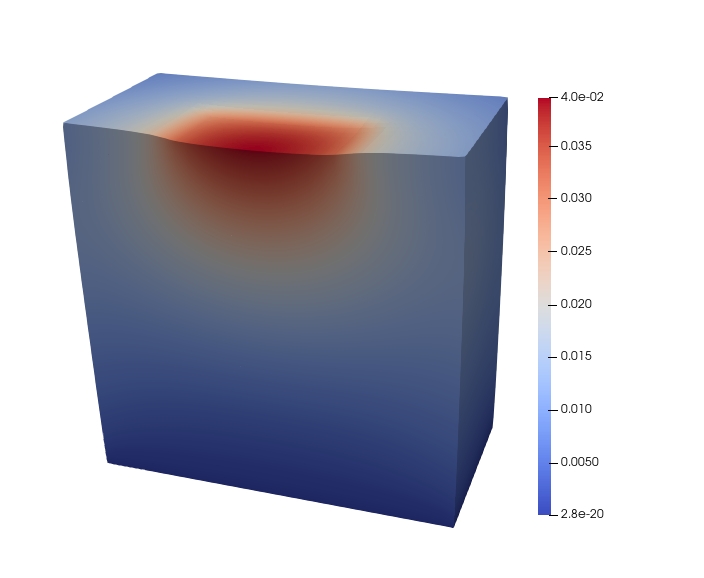}
        \caption{{Displacement magnitude $\lvert\mathbf{u}\rvert$ from Algorithm~\ref{al2}.}}
		\label{fig5c}
	\end{subfigure}
	\hfill
	\begin{subfigure}[t]{0.48\textwidth}
		\centering
		\includegraphics[width=\linewidth]{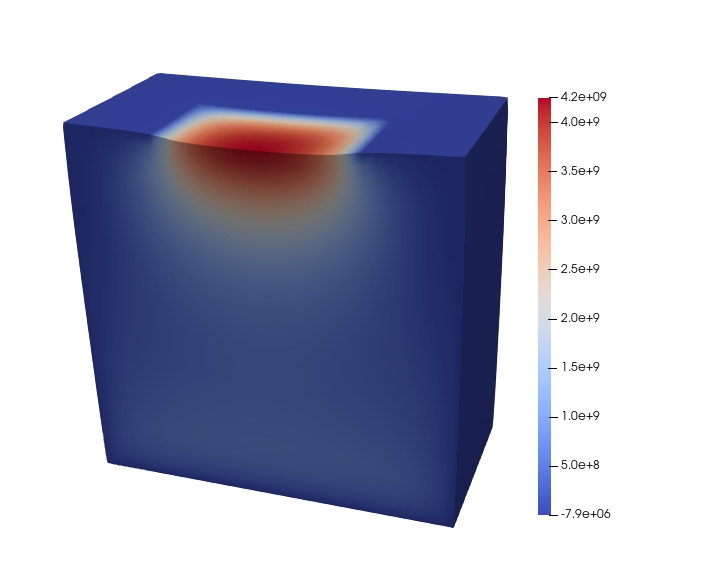}
		\caption{{Pressure $p$ from Algorithm~\ref{al2}.}}
		\label{fig5d}
	\end{subfigure}
	
	\renewcommand{\figurename}{\textbf{Fig}.}
	\caption{\footnotesize{Computed displacement and pressure fields for the footing benchmark.}}
	\label{fig5}
\end{figure}

{For the spatial discretization, we use the inf-sup-stable $(\boldsymbol{P}_2,P_1,P_1)$ finite element triplet on a uniform mesh with $h=1/30$, together with the time step $\Delta t=1/64$. A monolithic Crank--Nicolson solution computed at the same spatial and temporal resolution serves as the reference.}

\begin{figure}[!htbp]
	\centering
	\captionsetup[subfigure]{labelformat=simple}
\renewcommand\thesubfigure{(\alph{subfigure})}
	\begin{subfigure}[t]{0.49\textwidth}
		\centering
	\includegraphics[width=\linewidth]{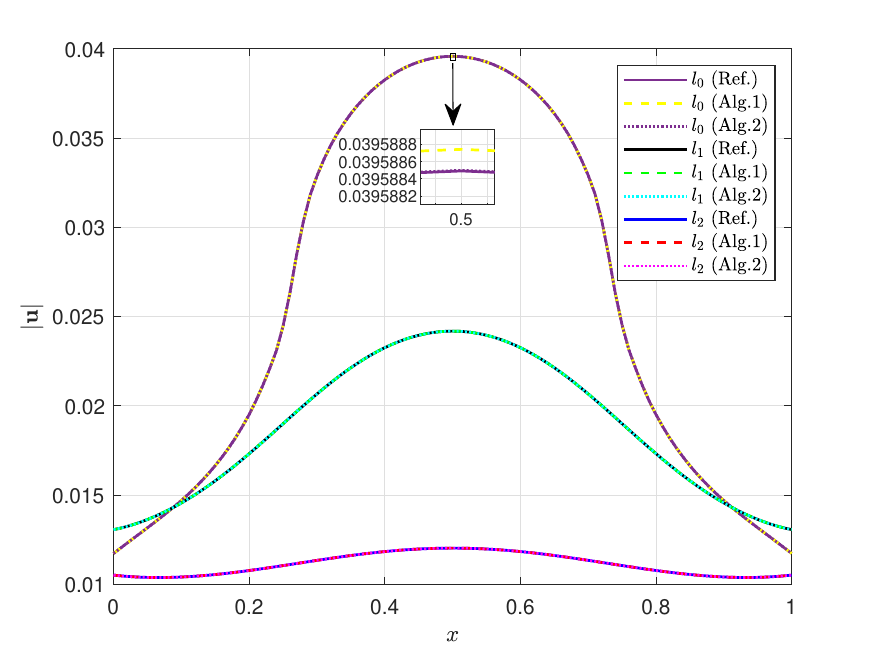}
		\caption{Displacement magnitude $\vert \mathbf{u} \vert$.}
		\label{fig6a}
	\end{subfigure}
	\hfill
    \vspace{-0.5cm}
	\begin{subfigure}[t]{0.49\textwidth}
		\centering
	\includegraphics[width=\linewidth]{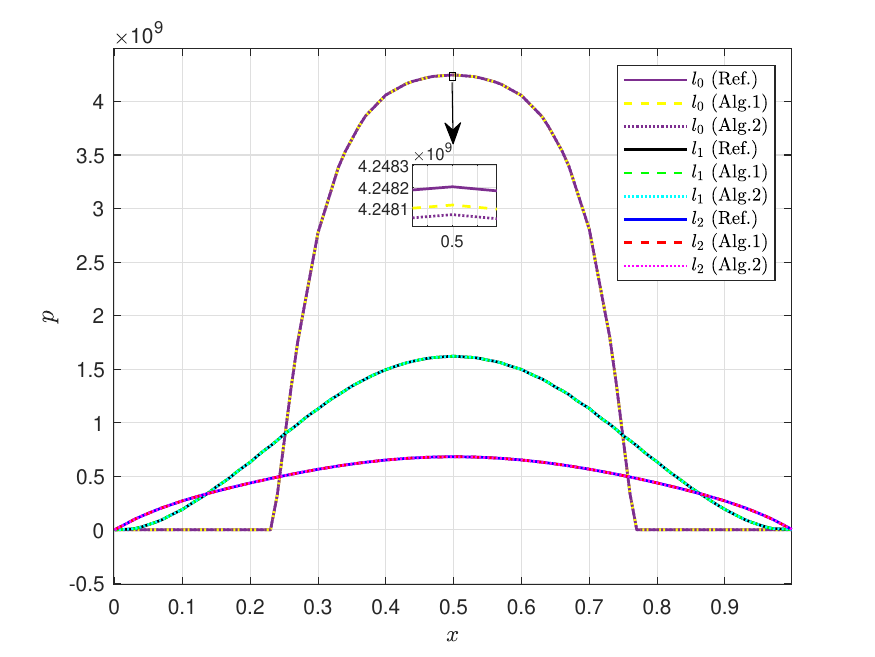}
		\caption{Pressure $p$.}
		\label{fig6b}
	\end{subfigure}
	\renewcommand{\figurename}{\textbf{Fig}.}
	\caption{{Comparison of the splitting solutions with the reference solution along the sampling lines.}}
	\label{fig6}
\end{figure}

{Figure~\ref{fig5} shows the computed pressure and displacement fields. We evaluate the solutions along three lines parallel to the $x$-axis, all with $y=0.5$ and with $z=1$, $0.75$, and $0.5$, respectively:}
\[
l_0=(x,0.5,1), \qquad l_1=(x,0.5,0.75), \qquad l_2=(x,0.5,0.5),
\qquad x\in[0,1].
\]
{On each line, we sample $101$ uniformly distributed points and evaluate $p$ and $|\boldsymbol{u}|$. Figure~\ref{fig6} compares Algorithms~\ref{al1} and \ref{al2} with the reference solution. Both splitting schemes agree closely with the reference profiles and therefore provide accurate approximations for this three-dimensional problem.}

{The two algorithms nevertheless favor different variables, as shown in Figure \ref{fig6}. Because Algorithm~\ref{al1} ends with a pressure correction, its pressure is closer to the reference pressure. By contrast, the final mechanics correction in Algorithm~\ref{al2} produces a more accurate displacement than Algorithm~\ref{al1}.}

\section{Conclusions}
	\label{con}
We developed two non-iterative, second-order predictor--corrector splitting schemes for the three-field Biot model. The feature is that the penalty perturbation is incorporated at the discrete level as a third-difference correction. This construction permits either a flow-first or a mechanics-first sequence while retaining separate flow and Stokes-type solves. Algebraically, both schemes are stabilized Crank--Nicolson formulations, and the correction is of sufficiently high order to preserve second-order consistency.

For the flow-first method, we established second-order temporal convergence under compatible second-order startup, the mild time-step restriction used in the discrete Gr\"onwall argument, and $\lambda\geq20\mu/\widetilde{\beta}^2$. For the mechanics-first method, a new Schur-complement reduction isolates the effective storage operator $\mathbf Q_m-\mathbf L_m$ and the normalized correction strength $\rho_h$. The resulting positive-real $G$-stability analysis proves second-order temporal convergence without any time-step restriction when $\rho_h<4/13$; the uniform inf-sup estimate gives the explicit sufficient condition $\lambda>9\mu/(2\widetilde{\beta}^2)$. In particular, the mechanics-first result supplies a rigorous convergence theorem under a weaker material bound than that used for the flow-first analysis. Neither proof invokes the classical weak-coupling condition, but the remaining material infsup assumptions are needed.

Numerical experiments show second-order convergence in the strong-coupling cases considered and illustrate the application of both splitting orderings to three-dimensional brain and footing poroelasticity problems. They also reveal a useful ordering effect: the final pressure correction in the flow-first method improves the pressure approximation, whereas the final mechanics correction in the mechanics-first method improves the displacement approximation. These results clarify both the theoretical role and the variable-dependent practical effect of the proposed correction step.

\section*{Acknowledgments}
{This work was supported by the National Key Research and Development Program of China (No.~2023YFA1011701) and the National Natural Science Foundation of China (Nos.~12571466 and 12501513). Q.~Cheng was supported by the National Natural Science Foundation of China (No.~12301522 and No.~12671479) and the Fundamental Research Funds for the Central Universities. J.~Zhao was supported by the China Postdoctoral Science Foundation (Nos.~GZB20240552 and 2024M762396).}

\bibliographystyle{siamplain}
\bibliography{final_9_6}
\end{document}